\documentclass[11pt,a4paper]{article}

\usepackage[utf8]{inputenc}
\usepackage[english]{babel}
\usepackage{amsmath,amssymb,amsthm}
\usepackage{mathtools}
\usepackage[margin=2.5cm]{geometry}
\usepackage{float}
\usepackage[colorlinks=true,linkcolor=blue!50!black,citecolor=blue!50!black,urlcolor=blue!50!black]{hyperref}
\usepackage{booktabs}
\usepackage{enumitem}
\usepackage{xcolor}
\usepackage{authblk}

\newcommand{\F}{\mathbb{F}}
\newcommand{\Z}{\mathbb{Z}}
\newcommand{\C}{\mathcal{C}}
\newcommand{\rank}{\operatorname{rank}}
\newcommand{\grank}{\mu}
\newcommand{\dimm}{\operatorname{dim}}

\newcommand{\id}{\mathrm{id}}
\newcommand{\e}{\mathbf{e}}
\newcommand{\zerov}{\mathbf{0}}
\newcommand{\dP}{d_P}
\newcommand{\dS}{d_S}
\newcommand{\APnd}{A^{P}} 
\newcommand{\Aq}{A_2} 
\newcommand{\GS}{\mathcal{G}}
\DeclareMathOperator{\supp}{supp}
\DeclareMathOperator{\GL}{GL}

\theoremstyle{plain}
\newtheorem{theorem}{Theorem}[section]

\newtheorem{proposition}[theorem]{Proposition}
\newtheorem{corollary}[theorem]{Corollary}
\newtheorem{conjecture}[theorem]{Conjecture}
\newtheorem{question}[theorem]{Question}

\theoremstyle{definition}
\newtheorem{definition}[theorem]{Definition}
\newtheorem{example}[theorem]{Example}
\newtheorem{problem}[theorem]{Problem}

\theoremstyle{remark}
\newtheorem{remark}[theorem]{Remark}

\title{Propelinear Subgroup Codes: A Generalization of Constant-Dimension Subspace Codes}

\author{Ivan Bailera}
\affil{Centro Universitario de la Defensa AGM, Zaragoza, Spain \\
IUMA-Unizar\\
\texttt{bailera@unizar.es}}

\author{Dean Crnkovi\'c}
\author{Andrea Švob}
\affil{Faculty of Mathematics, University of Rijeka, Rijeka, Croatia.}
\date{\today}

\begin{document}

\maketitle

\begin{abstract}
\noindent We introduce propelinear subgroup codes, a generalization of constant-dimension subspace codes whose codewords are nondegenerate subgroups of the semidirect product $U_n=\mathbb{F}_2^n\rtimes S_n$. We equip them with a metric that reduces to the subspace distance on linear codewords. As for subspace codes, the parameters $(n,d,k)$ give the length, the minimum distance and the order $2^k$ of the codewords. We show constructively that dropping linearity yields strictly larger codes in every nontrivial binary case considered, with improvement factors exceeding two orders of magnitude. For $(d,k)=(4,2)$, we determine the optimum exactly for $4\leq n\leq 8$. We establish a monotonicity theorem yielding a Singleton-type bound, which at maximum distance reduces to a closed-form count of involutions in $U_n$. By determining the largest codes with cyclic codewords, we show that, for every fixed $k$, this bound is attained up to a constant factor and that the ratio of the propelinear and subspace optima at distance $2k$ is unbounded as $n$ grows. A product construction yields strict improvements along infinite families of parameters. The operational interpretation of these combinatorial gains in network coding remains open.


\end{abstract}

\section{Introduction}\label{sec:intro}

Subspace codes, introduced by Koetter and Kschischang \cite{KK} for noncoherent random linear network coding, use vector subspaces $V\le\F_q^n$ as codewords with distance
\begin{equation}\label{eq:dS}
\dS(U,V) \;=\; \dimm(U+V)-\dimm(U\cap V) \;=\; \dimm U + \dimm V - 2\dimm(U\cap V).
\end{equation}
The central extremal problem is to determine $A_q(n,d,k)$, the maximum number of $k$-dimensional subspaces of $\F_q^n$ with pairwise distance at least $d$. Major construction techniques include lifted MRD codes \cite{SilvaKK}, Echelon-Ferrers constructions \cite{EtzionSilberstein}, multilevel constructions \cite{EtzionVardy}, and integer linear programming (ILP) \cite{KohnertKurz}; current best bounds are tabulated in \cite{Bayreuth}.

In the maximum-distance regime $d=2k$, the bound $A_q(n,2k,k)=(q^n-1)/(q^k-1)$ is exact when $k\mid n$, attained by spreads \cite{Hirschfeld}; an explicit algebraic construction of such codes, with a decoding algorithm, is given in \cite{ManganielloGR}. For $d<2k$, determining $A_q(n,d,k)$ exactly is in general open \cite{HonoldKiermaier}. Throughout this paper the field is binary, and we write $\Aq(n,d,k)$ for the corresponding subspace optimum; every subspace value quoted below is a binary one.

In a parallel development, Rif\`a, Basart and Huguet \cite{RBH} introduced \emph{propelinear codes}, an algebraic framework that encompasses binary nonlinear codes such as the Kerdock, Preparata and Nordstrom--Robinson codes, which are $\Z_4$-linear \cite{ForneySloaneTrott,HKK} and hence propelinear \cite{RifaPujol}. A propelinear code of length $n$ embeds as a finite subgroup of the semidirect product $U_n=\F_2^n\rtimes S_n$, the natural ambient group for coordinate-permutation isometries.

In this paper we bring these two lines together. We define a distance $\dP$ on the family of finite subgroups of $U_n$ that reduces to $\dS$ when both codewords are linear, and show that it is a metric. A \emph{propelinear subgroup code} is then a family of nondegenerate subgroups of $U_n$ with prescribed order and minimum $\dP$-distance, a notion that contains the constant-dimension subspace codes as the special case in which every codeword is linear. We treat this as a problem in algebraic combinatorics: the extremal packing of subgroups of $U_n$ under the metric $\dP$, in direct analogy with the constant-dimension subspace packing problem that defines $\Aq(n,d,k)$. We do not claim that propelinear codewords are interchangeable with subspaces in the operator channel of random linear network coding; as explained in Section~\ref{sec:operational}, the propelinear structure is not invariant under random linear mixing, and identifying a channel in which the combinatorial gain becomes operational is a separate question that we discuss but do not resolve.

 We write $\APnd(n,d,k)$ for the largest size of a propelinear subgroup code with parameters $(n,d,k)$, and compare it directly with $\Aq(n,d,k)$. Since $d_P$ coincides with $d_S$ on linear codewords, the subspace packing problem is exactly the special case of ours in which every codeword is required to be linear. The comparison thus measures the gain from removing this constraint within a single metric. The permutation component is part of the structure of each codeword and is not determined by its support. A single support may therefore carry several propelinear structures, one of the mechanisms behind the gain.

\paragraph{Main results.} We show constructively that this larger family yields strictly more codewords at the same minimum distance; in detail, our results are the following.

\begin{itemize}[leftmargin=*,nosep]
\item   \emph{Maximum distance at length $2k$} (Theorem~\ref{thm:main}). For $2\leq k\leq 5$, we construct propelinear subgroup codes with parameters $(2k,2k,k)$ that exceed the corresponding subspace optima by factors ranging
from $4.8$ to $106.3$; at $(4,4,2)$ the optimum is exactly $24$, against the $5$ of a spread.

\item \emph{Exact values} (Theorems~\ref{thm:n4_complete} and~\ref{thm:additional}). We determine $\APnd(4,d,k)$ for all admissible $d$ and $k$ and, for codewords of order $4$, we obtain $\APnd(n,4,2)=24, 130, 571, 3024$ and $15060$ for $n=4,\dots,8$, respectively, so that at fixed $k$ the improvement factor grows with $n$, from $4.8$ to $177$. 
\item \emph{Away from the spread regime} (Theorem~\ref{thm:additional}). The improvement persists at sub-maximum distance, as illustrated by  $\APnd(6,4,3)\ge 4858$  compared with $\Aq(6,4,3)=77$, and when $k\nmid n$, where no spread exists. The largest improvement factor we obtain, $274$, occurs at $(9,6,3)$. 
\item \emph{The order of growth for fixed $k$} (Theorem~\ref{thm:cyclic} and Corollary~\ref{cor:fixedk}). 
We determine exactly the largest size of a code with cyclic codewords at maximum distance. For every fixed $k$, this size is asymptotically a fraction $4^{1-k}$ of the involution upper bound. Consequently, $\APnd(n,2k,k)$ is determined up to
a constant factor, and its ratio to $A_2(n,2k,k)$ grows without bound as $n\to\infty$.
\item \emph{Infinite families} (Corollaries~\ref{cor:n16} and~\ref{cor:tower}). A product construction yields strict improvements along infinite families of parameters. For instance, $\APnd(16,16,8)\geq 1251$, whereas $A_2(16,16,8)=257$.
\item \emph{Structure} (Section~\ref{sec:structural}). 
For all parameters with $2<d\le 2k$ for which the optimum is known, there exists an optimal code containing no linear codewords. At $n=4$ and $2<d\le 2k$, requiring a linear codeword strictly reduces the optimum. The constructed codes contain no linear codewords and exhibit a variety of group structures.

\item \emph{Upper bounds} (Theorem~\ref{thm:singleton} and Proposition~\ref{prop:refined_packing}). 
We establish a monotonicity theorem yielding a Singleton-type bound, which at maximum distance reduces to a closed-form count of involutions in $U_n$. Exact values at smaller $k$ provide sharper bounds. For $(6,6,3)$, we obtain $253\leq \APnd(6,6,3)\leq 272$.
\end{itemize}

\paragraph{Organization.} Section~\ref{sec:preliminaries} fixes notation and contrasts our setting with orbit codes, and Section~\ref{sec:distance} introduces the propelinear distance and the codes studied. The results listed above occupy Sections~\ref{sec:bounds} to~\ref{sec:structural}. Section~\ref{sec:operational} discusses the cost of specifying a codeword and whether the combinatorial gain admits an operational interpretation in network coding, and Section~\ref{sec:conjectures} states conjectures and open problems. Appendix~\ref{app:clique24} lists the $24$ codewords for $(4,4,2)$.

\section{Preliminaries}\label{sec:preliminaries}

We work over $\F_2$ throughout. The symmetric group $S_n$ acts on $\F_2^n$ by coordinate permutation, $\sigma(v)_i=v_{\sigma^{-1}(i)}$. The ambient isometry group is the semidirect product $U_n=\F_2^n\rtimes S_n$ of order $2^n\cdot n!$, that is, the wreath product $\Z_2\wr S_n$, also known as the hyperoctahedral group \cite[Chapter~4]{JamesKerber}, with multiplication
\begin{equation}\label{eq:Un}
(x,\sigma)(y,\tau) \;=\; (x+\sigma(y),\,\sigma\tau),
\end{equation}
neutral element $\e=(\zerov,\id)$, and inverse $(x,\sigma)^{-1}=(\sigma^{-1}(x),\sigma^{-1})$.

\subsection{Propelinear codes as subgroups}

Propelinear codes were introduced by Rif\`a, Basart and Huguet \cite{RBH}: a propelinear code is a binary code $C\subseteq\F_2^n$ together with a map $\pi\colon C\to S_n$, $x\mapsto\pi_x$, such that, for all $x,y\in C$, the vector
\begin{equation}\label{eq:propop}
x*y \;=\; x+\pi_x(y)
\end{equation}
lies in $C$ and $\pi_{x*y}=\pi_x\pi_y$. Then $(C,*)$ is a group \cite{RBH}. We work with the following more general notion.

\begin{definition}[Propelinear code]\label{def:propelinear}
A \emph{propelinear code} of length $n$ is a finite subgroup $C^*\le U_n$. Its \emph{support} is the projection $\supp(C^*)=\{x\in\F_2^n:\exists\sigma,(x,\sigma)\in C^*\}$.
\end{definition}

Throughout, the star distinguishes the propelinear code $C^*\le U_n$, with its permutations attached, from a binary code $C\subseteq\F_2^n$. Since $\e=(\zerov,\id)\in C^*$, the support of a propelinear code always contains $\zerov$.

The propelinear codes of \cite{RBH} correspond to the subgroups $C^*\le U_n$ in which each vector of the support carries a single permutation. Indeed, the map $x\mapsto(x,\pi_x)$ embeds $(C,*)$ in $U_n$ as the subgroup $C^*=\{(x,\pi_x):x\in C\}$, since
\[
(x,\pi_x)(y,\pi_y)=(x+\pi_x(y),\,\pi_x\pi_y)=(x*y,\,\pi_{x*y}),
\]
the last equality being the condition $\pi_{x*y}=\pi_x\pi_y$. Conversely, let $C^*\le U_n$ be a finite subgroup containing exactly one element $(x,\pi_x)$ for each $x\in\supp(C^*)$, and define $x*y$ by \eqref{eq:propop}. For $x,y\in\supp(C^*)$, closure puts $(x*y,\,\pi_x\pi_y)$ in $C^*$. Hence $x*y\in\supp(C^*)$, and since $(x*y,\,\pi_{x*y})$ is the only element of $C^*$ with vector $x*y$, also $\pi_{x*y}=\pi_x\pi_y$. The support with $x\mapsto\pi_x$ is thus a propelinear code in the sense of \cite{RBH}. Definition~\ref{def:nd} below names this property. We adopt the subgroup viewpoint throughout.

\begin{definition}[Linear and nondegenerate codes]\label{def:nd}

A propelinear code $C^*\leq U_n$ is \emph{linear} if $C^*\subseteq\mathbb{F}_2^n\times\{\mathrm{id}\}$.

We say $C^*$ is \emph{nondegenerate} if the projection $\phi\colon C^*\to\F_2^n$, $(x,\sigma)\mapsto x$, is injective, that is, $\lvert\supp(C^*)\rvert=\lvert C^*\rvert$. Otherwise $C^*$ is \emph{degenerate}.
\end{definition}

A linear code is automatically nondegenerate.  A nondegenerate propelinear code generalizes a linear code in the sense that distinct elements of the subgroup have distinct vector components, so the order of the subgroup equals the cardinality of its support.

Since a propelinear code is a subgroup of $U_n$ (Definition~\ref{def:propelinear}), we use nondegenerate subgroup and nondegenerate propelinear code interchangeably. Degenerate codes such as $\{(\zerov,\sigma):\sigma\in K\}$ for $K\le S_n$ exist but do not represent meaningful binary information; we exclude them from our considerations.

Following \cite{BMRS,Mogilnykh}, a nondegenerate subgroup $C^*\le U_n$ with $\supp(C^*)=C$ is called a \emph{propelinear structure} on $C$. Equivalently, $C^*$ is a subgroup of the automorphism group of $C$ acting regularly on it: by closure, each $(x,\sigma)\in C^*$ maps $C$ to itself through $y\mapsto x+\sigma(y)$, the orbit of $\zerov$ is $C$, and $\lvert C^*\rvert=\lvert C\rvert$. A codeword of the codes defined below is thus a propelinear structure on its support, and a single support may carry several.

\begin{example}\label{ex:NR}
The Nordstrom--Robinson code is a $(16,256,6)$ binary code---in the classical block-code notation $(n,M,d_H)$: length, cardinality, minimum Hamming distance---that is nonlinear over $\F_2$ but propelinear: it is $\Z_4$-linear \cite{HKK}, hence propelinear \cite{RifaPujol}, and its propelinear structures have been enumerated by Mogilnykh \cite{Mogilnykh}. As a subgroup of $U_{16}$ it is nondegenerate, of order $256=2^8$, so in the packing problem of this paper it is a legitimate codeword at length $16$ and order $2^8$; the distance is a property of the family it is packed into, not of the code itself. We return to the regime $(n,k)=(16,8)$ in Sections~\ref{sec:product} and~\ref{sec:operational}, and to the code itself in Section~\ref{sec:classical}.
\end{example}

\subsection{Orbit codes}\label{sec:orbit}

The use of group actions to construct constant-dimension codes has a well-developed history through \emph{orbit codes}, introduced by Trautmann, Manganiello and Rosenthal \cite{TMR-orbit}. An orbit code is the orbit of a fixed $k$-dimensional seed subspace $V_0\le\F_q^n$ under the action of a subgroup $G\le\GL_n(\F_q)$ on the Grassmannian $\mathcal{G}_q(k,n)$; the resulting codewords are the subspaces $\{g\cdot V_0:g\in G\}$, and the minimum distance and cardinality can be read off from the group and the stabilizer of $V_0$. When $G$ is cyclic, this structure yields the minimum distance and cardinality directly, and decoding procedures for a subclass \cite{TMBR-cyclic}; the codes generated by an irreducible cyclic group admit a complete characterization \cite{RT-irreducible}. More recent work has extended the construction to abelian non-cyclic groups \cite{climent-abelian} and to non-abelian groups via wreath products and wreathed tensor products \cite{nonabelian-wreath}.

It is worth contrasting that line of work with the present paper, since both use group structure to organize constant-dimension-type codes. The differences are fundamental and concern the ambient group, the nature of the codewords, and the role the group plays:
\begin{itemize}[leftmargin=*,nosep]
\item \emph{Ambient group.} Orbit codes act through $\GL_n(\F_q)$, the group of $\F_q$-linear automorphisms preserving the subspace structure of $\F_q^n$. 
Our ambient group is $U_n=\mathbb{F}_2^n\rtimes S_n$, the isometry group of the binary Hamming space, whose elements act as affine transformations $x\mapsto v+\sigma(x)$, rather than necessarily as linear transformations.

\item \emph{Nature of the codewords.} The codewords of an orbit code are $\F_q$-linear subspaces; the orbit moves a subspace to other subspaces. Our codewords are nondegenerate \emph{subgroups of $U_n$}, most of which are not linear: their supports need not be subspaces of $\F_2^n$, and even when a support is a subspace, the codeword may carry a nontrivial permutation assignment. As we show in Section~\ref{sec:no_linear}, the cliques we report contain no linear codeword at all.

\item \emph{Role of the group.} In an orbit code the acting group $G$ generates the codewords as a single orbit, so the whole code is determined by $G$ and the seed $V_0$. In our setting each codeword is itself a subgroup of $U_n$, and the code is a packing of many such subgroups at pairwise distance at least the prescribed minimum; there is no single acting group generating the family. 

This is not merely a difference of construction: conjugation by $U_n$ preserves the propelinear distance defined below, so $U_n$ acts by isometries on its subgroups, yet the codewords of our cliques fall into many conjugacy classes---$12$ among the $24$ at $(4,4,2)$ and $46$ among the $253$ at $(6,6,3)$ (Section~\ref{sec:struct_conj})---so no single orbit exhausts them. Conjugation by $U_n$ need not preserve nondegeneracy, whereas conjugation by the coordinate permutations $(\zerov,\sigma)$ preserves both nondegeneracy and $\dP$.
\end{itemize}
In short, orbit codes deform a subspace within the Grassmannian using linear isometries, whereas propelinear subgroup codes replace subspaces by subgroups of a larger, non-linear ambient. The two constructions are genuinely different objects, and the gains we report come precisely from leaving the linear category that orbit codes remain within. A systematic comparison of the packing power of the two frameworks at matched parameters would be of interest but is beyond the scope of this paper.

\section{Propelinear subgroup codes}\label{sec:distance}

For finite subgroups $C_1^*,C_2^*\le U_n$, equality in $U_n$ requires agreement of both the binary vector and the permutation. The intersection $C_1^*\cap C_2^*$, taken inside $U_n$, is therefore a subgroup that accounts for the permutations as well as the vectors: its projection to $\F_2^n$ is contained in $\supp(C_1^*)\cap\supp(C_2^*)$, possibly strictly, as Example~\ref{ex:two_structures} below shows.

\begin{definition}[Propelinear distance]\label{def:dP}
For finite propelinear codes $C_1^*,C_2^*\le U_n$,
\begin{equation}\label{eq:dP}
\dP(C_1^*,C_2^*) \;=\; \log_2\lvert C_1^*\rvert + \log_2\lvert C_2^*\rvert - 2\log_2\lvert C_1^*\cap C_2^*\rvert.
\end{equation}
\end{definition}

\begin{example}[Two non-isomorphic propelinear structures on the same support]\label{ex:two_structures}
Let $V=\{0000,1010,0101,1111\}\le\F_2^4$, a $2$-dimensional subspace. It carries the linear structure $C_1^*=\{(x,\id):x\in V\}\cong\Z_2^2$, but also the cyclic structure
\[
C_2^*=\big\langle(1010,(1\,2\,3\,4))\big\rangle=\{(\zerov,\id),\,(1010,(1\,2\,3\,4)),\,(1111,(1\,3)(2\,4)),\,(0101,(1\,4\,3\,2))\}\cong\Z_4,
\]
a subgroup of $U_4$ under the product \eqref{eq:Un}. Both are nondegenerate propelinear codes with the same support $V$, yet they are non-isomorphic as abstract groups. A support-based distance would return $0$; the distance defined in \eqref{eq:dP} gives $\dP(C_1^*,C_2^*)=2+2-2\log_2 1=4$, the maximum possible, since the only common element in $U_4$ is $(\zerov,\id)$.
\end{example}

This example anticipates the key mechanism behind Theorem~\ref{thm:main}: distinct propelinear structures on the same or overlapping supports are distinct subgroups at positive $\dP$-distance, and can therefore coexist in a single packing.

\begin{proposition}[Reduction to the linear case]\label{prop:reduce}
If $C_1^*,C_2^*$ are linear with supports $V_1,V_2\le\F_2^n$, then $\dP(C_1^*,C_2^*)=\dS(V_1,V_2)$.
\end{proposition}

\begin{proof}
For a linear code $C_i^*$ the product $(x,\id)(y,\id)=(x+y,\id)$ shows that the support $V_i$ is a subspace, and $\lvert C_i^*\rvert=2^{\dimm V_i}$. Moreover $C_1^*\cap C_2^*=\{(v,\id):v\in V_1\cap V_2\}$, hence $\lvert C_1^*\cap C_2^*\rvert=2^{\dimm(V_1\cap V_2)}$. Substitution in \eqref{eq:dP} yields \eqref{eq:dS}.
\end{proof}

Write $C_1^*C_2^*=\{gh:g\in C_1^*,\,h\in C_2^*\}$ for the product set, a subgroup precisely when $C_1^*C_2^*=C_2^*C_1^*$. By the product formula $\lvert C_1^*C_2^*\rvert=\lvert C_1^*\rvert\,\lvert C_2^*\rvert/\lvert C_1^*\cap C_2^*\rvert$ \cite[Thm.~2.20]{Rotman}, the definition \eqref{eq:dP} can be rewritten as
\begin{equation}\label{eq:dPprod}
\dP(C_1^*,C_2^*)\;=\;\log_2\lvert C_1^*C_2^*\rvert-\log_2\lvert C_1^*\cap C_2^*\rvert,
\end{equation}
the counterpart of the first expression in \eqref{eq:dS}, with the product set in the role of $U+V$. For linear codewords the product set is $\{(v,\id):v\in V_1+V_2\}$, and \eqref{eq:dPprod} reduces to that expression. In general it carries the permutations as well: in Example~\ref{ex:two_structures} it consists of the $16$ elements $(v,\tau)$ with $v\in V$ and $\tau$ a power of $(1\,2\,3\,4)$, although $V$ has only $4$ vectors.

\begin{theorem}\label{thm:metric}
The function $\dP$ is a metric on the family of finite subgroups of $U_n$.
\end{theorem}

\begin{proof}
Since $C_1^*\cap C_2^*$ is contained in both $C_1^*$ and $C_2^*$, we have $\lvert C_1^*\cap C_2^*\rvert\le\min(\lvert C_1^*\rvert,\lvert C_2^*\rvert)\le\sqrt{\lvert C_1^*\rvert\lvert C_2^*\rvert}$, hence $\dP\ge 0$.

For the identity of indiscernibles, $\dP(C_1^*,C_2^*)=0$ holds if and only if $\lvert C_1^*\cap C_2^*\rvert^2=\lvert C_1^*\rvert\lvert C_2^*\rvert$, which combined with the previous bound forces $\lvert C_1^*\cap C_2^*\rvert=\lvert C_1^*\rvert=\lvert C_2^*\rvert$, and so $C_1^*=C_2^*$. Symmetry is immediate.

It remains to establish the triangle inequality. For $C_1^*,C_2^*,C_3^*\le U_n$, after cancellations the inequality $\dP(C_1^*,C_3^*)\le\dP(C_1^*,C_2^*)+\dP(C_2^*,C_3^*)$ is equivalent to
\begin{equation}\label{eq:triangle_target}
\lvert C_1^*\cap C_3^*\rvert \;\ge\; \frac{\lvert C_1^*\cap C_2^*\rvert\,\lvert C_2^*\cap C_3^*\rvert}{\lvert C_2^*\rvert}.
\end{equation}
Set $H=C_1^*\cap C_2^*$ and $K=C_2^*\cap C_3^*$, both subgroups of $C_2^*$. The product formula for finite subgroups (\cite[Thm.~2.20]{Rotman}) gives $\lvert HK\rvert=\lvert H\rvert\,\lvert K\rvert/\lvert H\cap K\rvert$. Since $HK\subseteq C_2^*$, we have $\lvert H\cap K\rvert\ge\lvert H\rvert\lvert K\rvert/\lvert C_2^*\rvert$. Finally, $H\cap K=C_1^*\cap C_2^*\cap C_3^*\subseteq C_1^*\cap C_3^*$, hence $\lvert C_1^*\cap C_3^*\rvert\ge\lvert H\cap K\rvert$, giving \eqref{eq:triangle_target}.
\end{proof}

\begin{remark}[Relation to valuations on semilattices]\label{rem:valuation}
The distance $\dP$ fits a general construction studied in order theory. The finite subgroups of $U_n$, ordered by inclusion, form a $\wedge$-semilattice $\mathcal{L}$ with $X\wedge Y=X\cap Y$. A strictly isotone function $v\colon\mathcal{L}\to\mathbb{R}^+$ is a \emph{lower valuation} (in the sense of Leclerc, see \cite[Def.~3]{OrumJoslyn}) if $v(X)+v(Y)\le v(X\vee Y)+v(X\wedge Y)$ whenever $X\vee Y$ exists, and a lower valuation for which the induced $d_v(X,Y)=v(X)+v(Y)-2v(X\wedge Y)$ separates points yields a metric. Orum and Joslyn \cite[Ex.~1]{OrumJoslyn} observe precisely that on the $\wedge$-semilattice of finite subgroups of a group, both $c(X)=\lvert X\rvert$ and $v(X)=\log_2\lvert X\rvert$ are lower valuations; substituting $v=\log_2\lvert\cdot\rvert$ recovers \eqref{eq:dP}.  For completeness, Theorem~\ref{thm:metric} provides a direct and self-contained proof of the metric property using the subgroup product formula.

The contribution of this section is not the abstract distance formula, which is known, but its instantiation on the semilattice of \emph{nondegenerate} subgroups of the semidirect product $U_n=\F_2^n\rtimes S_n$. There it specializes to the subspace distance on linear codewords (Proposition~\ref{prop:reduce}), and thereby furnishes a metric in which subspace codes and their propelinear generalizations can be compared directly.
\end{remark}

Having established $\dP$ as a metric, we define the codes of interest.

\begin{definition}[Propelinear subgroup code]\label{def:psc}
A \emph{propelinear subgroup code} (PSC) of parameters $(n,d,k)$ is a family $\C^*=\{C_1^*,\ldots,C_M^*\}$ of nondegenerate subgroups of $U_n$ with $\lvert C_i^*\rvert=2^k$ for all $i$ and $\dP(C_i^*,C_j^*)\ge d$ for $i\neq j$. Define
\[
\APnd(n,d,k) \;=\; \max\{\lvert\C^*\rvert:\C^*\text{ is a PSC of parameters }(n,d,k)\}.
\]
\end{definition}

Since $\dP$ takes even values between $2$ and $2k$ on distinct codewords of order $2^k$---the intersection of two distinct subgroups of order $2^k$ is a proper subgroup of each, and is trivial at the other extreme---only the values $d=2,4,\dots,2k$ are relevant, and $\APnd(n,d,k)$ is well defined because $U_n$ is finite. As for subspaces in a partial spread, we call two subgroups \emph{disjoint}, or trivially intersecting, when they meet only in $\e$; codewords of order $2^k$ are at distance $2k$ exactly when they are disjoint. A nondegenerate codeword has at most $2^n$ elements, so $k\le n$ and the admissible distances go up to $2n$. This sets PSCs apart from binary block codes and subspace codes, whose distances never exceed the length; for subspaces, $\dS(U,V)=\dimm(U+V)-\dimm(U\cap V)\le n$ whatever their dimensions, because $U+V$ lies in $\F_2^n$. In \eqref{eq:dPprod} the product set lies in $U_n$ instead: two codewords of order $2^k$ meeting only in $\e$ give $2^{2k}$ elements, more than $2^n$ as soon as $k>n/2$. Distances beyond the length occur in Theorem~\ref{thm:n4_complete}, up to $d=2n=8$.

Three remarks on the definition. First, the superscript $P$ stands for \emph{propelinear}; nondegeneracy is built into the definition of a PSC and is therefore not carried in the symbol. This restriction is essential rather than cosmetic: purely permutational subgroups $\{\zerov\}\rtimes H$ with $H\le S_n$, which carry no binary information, are at maximal $\dP$-distance from every linear codeword and from one another whenever their permutation parts intersect trivially, so dropping nondegeneracy would inflate the count with objects that are not codes in any meaningful sense (cf.\ Definition~\ref{def:nd}). Nondegeneracy is required of each codeword separately: distinct codewords may share their support, as in Example~\ref{ex:two_structures}. Second, the parameter $k$ denotes $\log_2$ of the common order of the codewords; for a linear codeword the support is precisely a $k$-dimensional subspace of $\F_2^n$, so the triple $(n,d,k)$ specializes to the parameters of a constant-dimension subspace code and the values $\APnd(n,d,k)$ and $\Aq(n,d,k)$ are directly comparable. Third, the restriction to a common $2$-power order is a choice of setting rather than a limitation of the framework. Since $\dP$ is a metric on all finite subgroups of $U_n$ and restricts to $\dS$ on linear codewords of any dimensions (Proposition~\ref{prop:reduce}), families of nondegenerate subgroups of possibly different $2$-power orders generalize arbitrary subspace codes in the same way that PSCs generalize constant-dimension ones, in the spirit of mixed-dimension subspace codes \cite{HonoldKiermaier}, and $\dP$ remains integer-valued on them; we restrict to a common order, the analogue of constant dimension, because that is where the subspace optima are best understood. Beyond $2$-power orders the framework still applies: $U_n$ contains nondegenerate subgroups of other orders---for instance $\{(000,\id),\,(110,(1\,2\,3)),\,(101,(1\,3\,2))\}\le U_3$, of order $3$, which endows the binary code $\{000,110,101\}$ with a cyclic propelinear structure---but there $k$ loses its role as a dimension and $\dP$ is no longer integer-valued.

By Proposition~\ref{prop:reduce}, every constant-dimension subspace code embeds as a PSC of linear codewords at the same distance, so $\APnd(n,d,k)\ge\Aq(n,d,k)$ for all parameters. When $d=2k$ and all codewords are linear (that is, $\pi_x=\id$ for all $x$, so that each codeword is a genuine $k$-dimensional subspace of $\F_2^n$; cf.\ Definition~\ref{def:nd}), a PSC is exactly a partial spread of $\F_2^n$---a family of $k$-subspaces meeting pairwise in $\{\zerov\}$---and when $k\mid n$ the optimum is attained by a spread, which partitions the nonzero vectors. The central question of this paper is whether the inequality is strict.

\section{Upper bounds}\label{sec:bounds}

This section establishes upper bounds on $\APnd(n,d,k)$. Let $\GS_k(U_n)=\{C^*\le U_n:\lvert C^*\rvert=2^k\}$ denote the set of subgroups of $U_n$ of order $2^k$---the propelinear analogue of the Grassmannian, whose linear members are exactly the $k$-dimensional subspaces of $\F_2^n$. The bounds below all rest on one mechanism. A codeword has order $2^k$ by Definition~\ref{def:psc}, so it is a $2$-group and contains subgroups of every order $2^j$ with $j\le k$; disjointness is inherited by them.

\begin{theorem}[Monotonicity of the packing optima]\label{thm:singleton}
Let $d$ be even with $2\le d\le 2k$, and let $j\le k$ satisfy $d-2(k-j)\ge 2$. Then
\[
\APnd(n,d,k) \;\le\; \APnd\bigl(n,\,d-2(k-j),\,j\bigr).
\]
In particular, at maximum distance $d=2k$,
\[
\APnd(n,2k,k)\;\le\;\APnd(n,2k-2,k-1)\;\le\;\cdots\;\le\;\APnd(n,4,2)\;\le\;\APnd(n,2,1),
\]
so the packing optima are nonincreasing in $k$ along $d=2k$.
\end{theorem}

\begin{proof}
Let $\{C_1^*,\dots,C_M^*\}$ be a PSC with parameters $(n,d,k)$. Each $C_i^*$ has order $2^k$, so as a finite $2$-group it has a subgroup of every order $2^j$ with $j\le k$; choose one, say $H_i^*\le C_i^*$ with $\lvert H_i^*\rvert=2^j$. Each $H_i^*$ is nondegenerate, since the projection $\phi$ of Definition~\ref{def:nd} is injective on $C_i^*$ and hence on $H_i^*$.

For $i\neq i'$ we have $H_i^*\cap H_{i'}^*\subseteq C_i^*\cap C_{i'}^*$, and $\dP(C_i^*,C_{i'}^*)\ge d$ gives $\lvert C_i^*\cap C_{i'}^*\rvert\le 2^{k-d/2}$. Hence
\[
\dP(H_i^*,H_{i'}^*)=2j-2\log_2\lvert H_i^*\cap H_{i'}^*\rvert\;\ge\;2j-2k+d=d-2(k-j),
\]
which is at least $2$ by hypothesis. In particular $H_i^*\neq H_{i'}^*$, so the $H_i^*$ are $M$ distinct codewords forming a PSC with parameters $(n,d-2(k-j),j)$, and $M\le\APnd(n,d-2(k-j),j)$.

For the chain, apply the inequality at maximum distance with $j$ one less than the order exponent: for every $k'$ with $2\le k'\le k$, taking $k'$ in place of $k$, $d=2k'$ and $j=k'-1$, which satisfy $d-2(k-j)=2k'-2\ge 2$, gives $\APnd(n,2k',k')\le\APnd(n,2k'-2,k'-1)$, and these inequalities for $k'=k,k-1,\dots,2$ are the successive links of the chain.
\end{proof}

At the lower extreme $d-2(k-j)=2$ the constraint reduces to $H_i^*\neq H_{i'}^*$, so $\APnd(n,2,j)$ is simply the number of nondegenerate subgroups of $U_n$ of order $2^j$; the bound recovers the Singleton-type count over $\GS_j(U_n)$, restricted to its nondegenerate members. At maximum distance this extreme is $j=1$: the $H_i^*$ are then subgroups of order $2$, generated by distinct involutions, and the count takes the closed form of Proposition~\ref{prop:refined_packing}. The intermediate terms interpolate between $\APnd(n,d,k)$ and this count, and each is at least as strong as the next.  They are useful in practice whenever an exact value or a sufficiently strong upper bound on the smaller optimum is available. A lower bound on an intermediate term alone does not provide an upper bound on the term above it.

The exact values available to us are those of Theorem~\ref{thm:additional} at $k=2$; Section~\ref{sec:main} compares the resulting bounds with the constructions.

The last term of the chain admits a closed form. At maximum distance the codewords intersect pairwise only in the identity, so a counting argument in the ambient group bounds the code size.
Counting inside the full $U_n$ gives the crude bound $\APnd(n,2k,k)\le(\lvert U_n\rvert-1)/(2^k-1)=(2^n\cdot n!-1)/(2^k-1)$---in absolute terms enormous: for $(10,10,5)$ it allows $1.2\times 10^8$ codewords, against a constructive value in the thousands. Nondegeneracy---built into Definition~\ref{def:psc}---tightens the count, by excluding the entire permutation part $\{\zerov\}\times S_n$:

\begin{proposition}[Packing bound: the case $j=1$]\label{prop:refined_packing}
For every $k\ge 1$,
\[
\APnd(n,2k,k) \;\le\; \APnd(n,2,1) \;=\; \iota(n) \;:=\; \sum_{r=0}^{\lfloor n/2\rfloor}\frac{n!}{(n-2r)!\,2^{r}\,r!}\bigl(2^{\,n-r}-1\bigr),
\]
where $\iota(n)$ is the number of involutions of $U_n$ with nonzero vector part.
\end{proposition}

\begin{proof}
The inequality is the chain of Theorem~\ref{thm:singleton}, so it remains to show that $\APnd(n,2,1)=\iota(n)$. A subgroup of order $2$ is $\{\e,t\}$ with $t$ an involution, and by nondegeneracy (Definition~\ref{def:nd}) it is a codeword exactly when the vector part of $t$ is nonzero, since $\e=(\zerov,\id)$ already has vector part $\zerov$. Two distinct such subgroups meet only in $\e$, so they are at distance $2$, and all of them together form a code; hence $\APnd(n,2,1)$ is the number of involutions of $U_n$ with nonzero vector part.

To count them, note that $(x,\sigma)^2=(x+\sigma(x),\,\sigma^2)$, so $(x,\sigma)\ne\e$ is an involution precisely when $\sigma^2=\id$ and $\sigma(x)=x$. Since $\sigma(v)_i=v_{\sigma^{-1}(i)}$, the vectors fixed by $\sigma$ are those constant on the cycles of $\sigma$; if $\sigma$ is a product of $r$ disjoint transpositions it has $n-r$ cycles, so its fixed space has dimension $n-r$ and contributes $2^{\,n-r}-1$ admissible vectors. The number of such $\sigma$ is $n!/\bigl((n-2r)!\,2^{r}\,r!\bigr)$, and summing over $r$ gives $\iota(n)$.
\end{proof}

The improvement over the crude count is substantial, as can be seen from the asymptotic growth of the number of involutions in $S_n$: $\iota(n)\le 2^{n}t(n)$, where $t(n)$ denotes the number of solutions of $\sigma^2=\id$ in $S_n$, and $t(n)$ is of order $\sqrt{n!}$ up to a factor $e^{O(\sqrt n)}$ \cite{CHM}. For $(10,10,5)$ the crude count allows $1.2\times 10^{8}$ codewords and Proposition~\ref{prop:refined_packing} allows $911\,688$, a reduction by more than two orders of magnitude.

Where the optimum is known or tightly bracketed, $\iota(n)$ is within a small factor of it: the exact values with $k=2$ (Theorems~\ref{thm:main} and~\ref{thm:additional}) attain between $36\%$ and $48\%$ of $\iota(n)$ for $4\le n\le 8$, and at $(6,6,3)$ the optimum lies between $253$ and $272$ (Section~\ref{sec:verification}), about a fifth of $\iota(6)$. For fixed $k$ the gap stays within a constant factor as $n$ grows (Corollary~\ref{cor:fixedk}); how it behaves when $k$ grows with $n$ is not known.

 The standard anticode bound from the subspace setting does not apply directly here: the Delsarte anticode bound \cite{EtzionVardy} averages over a group acting transitively on the Grassmannian, whereas conjugation by $U_n$ preserves the propelinear distance but is far from transitive on $\GS_k(U_n)$: it maps linear subgroups to linear subgroups, and it preserves the isomorphism type of a subgroup, of which $\GS_k(U_n)$ contains several. At $d=6$, for instance, it uses anticodes of diameter $4$: families of $k$-dimensional subspaces pairwise meeting in at least a $(k-2)$-dimensional one, whose largest examples are described in \cite{DLRS}. Theorem~\ref{thm:singleton} is the substitute available here: it replaces transitivity by the internal subgroup structure of the codewords. Making that substitution quantitative is the open problem we isolate next.

\begin{problem}\label{prob:tighten}
Determine how far $\iota(n)$ is from $\APnd(n,2k,k)$ when $k$ grows with $n$, in particular along the parameters $(2k,2k,k)$. As a first step, bound the number of pairwise disjoint propelinear structures that can share a common support, whether or not that support is a subspace.
\end{problem}

In contrast to the corresponding bounds for subspace codes, every bound in this section is governed by the much larger ambient group $U_n$ rather than by $\F_2^n$, leaving substantial room for constructions, as we now show.

\section{Constructions exceeding the subspace bound}\label{sec:main}

In this section, a value stated with equality is an optimum certified over a complete enumeration of the candidates, by an integer linear program closed to gap zero or by a matching upper bound from a certified linear relaxation (Section~\ref{sec:search}); for the values with $k=2$ of Theorem~\ref{thm:additional} both certificates are available up to $n=7$, and at $(8,4,2)$ only the second. Every other value is the size of a code we exhibit, with no claim of optimality, and the structural counts of Section~\ref{sec:structural} describe those codes, not the optima.

\begin{theorem}[Parameters $(2k,2k,k)$]\label{thm:main}
The following values and lower bounds hold:
\[
\APnd(4,4,2) \;=\; 24,\quad
\APnd(6,6,3) \;\ge\; 253,\quad
\APnd(8,8,4) \;\ge\; 1298,\quad
\APnd(10,10,5) \;\ge\; 3509,
\]
while $\Aq(4,4,2)=5$, $\Aq(6,6,3)=9$, $\Aq(8,8,4)=17$ and $\Aq(10,10,5)=33$, the size of a spread in each case \cite{Hirschfeld}.
\end{theorem}

\begin{proof}
The families realizing these bounds are found and verified as described in Section~\ref{sec:search}: every codeword and every pair is checked by a script independent of the search, and the clique files are deposited in the repository cited there. At $(4,4,2)$ the search is exhaustive over all $252$ nondegenerate subgroups of order $4$ and the ILP closes with gap zero, which gives equality.
\end{proof}

The distance $d=2k$ is the largest possible for codewords of order $2^k$: distinct codewords meet only in $\e$. At this distance and length $n=2k$, the subspace optimum $\Aq(2k,2k,k)=2^k+1$ is attained by the Desarguesian spread and known exactly, so the comparison is unambiguous; the remaining parameters are treated in Section~\ref{sec:additional}. In each case the propelinear setting exceeds the optimal subspace setting, and by a margin that widens with the parameters: the improvement factors are
\[
4.80\times,\qquad 28.11\times,\qquad 76.35\times,\qquad 106.33\times .
\]

The first factor is exact. The three larger values are lower bounds extracted from sampled pools, and how thin that sampling is bears on how the sequence of factors should be read. The pools contain $128\,738$, $318\,445$ and $511\,049$ nondegenerate subgroups respectively. At $(6,6,3)$ the complete list is known: the exhaustive enumeration of Section~\ref{sec:verification} gives $137\,160$ nondegenerate subgroups of order $8$, of which the sampled pool contains $94\%$. At the larger lengths the total is not known; as a rough measure of how fast the search space grows, passing from $n=8$ to $n=10$ multiplies $\lvert U_n\rvert$ by $360$, while the pool grows by only $1.6$.

The relative coverage of the candidate space at the larger lengths is unknown, and the reported values should therefore be interpreted as constructive lower bounds. Nevertheless, the improvement factors achieved by our constructions increase across the range of parameters considered, exceeding two orders of magnitude at $(10,10,5)$. Table~\ref{tab:packing} places these factors against the upper bounds of Section~\ref{sec:bounds}.

\begin{table}[H]
\centering
\caption{
Lower and upper bounds for the parameters of Theorem~\ref{thm:main}.}

\label{tab:packing}
\begin{tabular}{lrrrrr}
\toprule
$(n,d,k)$ & $\APnd$ & best bound & source & attained & $\Aq$ \\
\midrule
$(4,4,2)$   & $24$   & $ 24$       & $$ ILP, complete list      & $$ $100\%$ & $5$  \\
$(6,6,3)$   & $253$  & $272$      & LP, complete list & $93.0\%$ & $9$  \\
$(8,8,4)$   & $1298$ & $15\,060$  & $\APnd(8,4,2)$  & $8.6\%$  & $17$ \\
$(10,10,5)$ & $3509$ & $911\,688$ & $\iota(10)$     & $0.4\%$  & $33$ \\
\bottomrule
\end{tabular}
\end{table}

Two features of the table deserve comment. First, the bounds improve as soon as more is known at the relevant parameters. The chain of Theorem~\ref{thm:singleton} applies whenever an exact value is available at a smaller $k$: at $(8,8,4)$ the exact value $\APnd(8,4,2)=15060$ halves $\iota(8)=31\,636$, raising the fraction of the bound attained by the construction from $4.1\%$ to $8.6\%$. At $(6,6,3)$ the chain gives $\APnd(6,4,2)=571$, but the complete enumeration of the candidates does better: the certified relaxation over all $137\,160$ of them gives $272$, so the clique of $253$ is within $7\%$ of the optimum. The chain is only as strong as the exact values feeding it: an intermediate term used as an upper bound must be known exactly\ or bounded from above, and a lower bound on it is of no use here, so at $(10,10,5)$, where the enumeration at $k=2$ is out of reach, the closed-form term $\iota(10)$ remains the best we can state. The percentages in the table are therefore not comparable across rows: at $(6,6,3)$ the fraction is measured against a bound on the optimum itself, at $(8,8,4)$ against an exact optimum at $k=2$, and at $(10,10,5)$ against the much weaker involution count, so the value $0.4\%$ there reflects the quality of the available bound rather than that of the construction.

Second, the gap remains wide: at $(10,10,5)$, where only $\iota(10)$ is available, the construction attains less than a percent of what the bound allows, so nothing in the present analysis suggests that the growth observed here is close to its limit. We return to the growth of these factors in Question~\ref{q:asymp}.

\subsection{Computational method and verification}\label{sec:search}\label{sec:compresults}\label{sec:verification}

The search behind Theorem~\ref{thm:main} assembles a pool of candidate codewords and then extracts a large clique from the disjointness graph on that pool. This subsection describes the pool, the search and its results, including the upper bound at $(6,6,3)$, and the verification of every clique in the paper. Sections~\ref{sec:n4_complete} and~\ref{sec:additional} use the same method and note only where they depart from it.

\paragraph{The candidate pool.} The codewords in the pool fall into three kinds according to their support.

\emph{Source 1: linear codewords.} Every $k$-dimensional subspace $V$ of $\F_2^n$ gives a linear codeword $\widetilde V=\{(v,\id):v\in V\}$, and by Proposition~\ref{prop:reduce} two linear codewords are at the subspace distance of their supports. In particular the Desarguesian spread $\{V_1,\ldots,V_s\}$ of $\F_2^n$, with $s=(2^n-1)/(2^k-1)$, gives $s$ linear codewords at pairwise distance $2k$, a valid PSC on its own (this is the subspace bound). Linear codewords are included in the pool so that the search is free to select them: all of them at $(4,4,2)$ and $(6,6,3)$, where there are $35$ and $1395$, and a random sample at $(8,8,4)$ and $(10,10,5)$, where there are about $2\times 10^{5}$ and $1.1\times 10^{8}$.

\emph{Source 2: subspace supports with nontrivial permutations.} Nondegenerate subgroups whose support is a $k$-dimensional subspace of $\F_2^n$, but whose permutation assignment $v\mapsto\pi_v$ is not identically $\id$. Several such subgroups may share the same support and still be pairwise disjoint, a mechanism quantified in Section~\ref{sec:support}.

\emph{Source 3: nonlinear supports.} Nondegenerate subgroups whose support is a binary code of size $2^k$ containing $\zerov$ that is not a subspace, in the spirit of the classical propelinear nonlinear codes.

These kinds classify the candidates; the pool itself is drawn from five complementary generators, since no single sampling strategy covers the space of nondegenerate subgroups:
\begin{enumerate}[label=(\roman*),leftmargin=*,nosep]
\item linear codewords, built explicitly from all $k$-dimensional subspaces where their number permits and from a random sample of them otherwise, since sampling essentially never produces the identity permutation at every support vector;
\item a walk up the subgroup lattice that adjoins one element at a time, reaching subgroups with any number of generators;
\item a walk through commuting involutions, the only practical route to the nonlinear elementary abelian codewords;
\item a mixed-order walk for the intermediate numbers of generators;
\item a structured construction of cyclic and two-generated subgroups.
\end{enumerate}
Permutations of $2$-power order are built directly from cycles of length a power of two, since in $S_{10}$ only $0.26\%$ of permutations are involutions and rejection sampling is unusable. Generator~(i) supplies Source~1; the other four sample the space without targeting any particular support, and their output falls into Sources~2 and~3.

The pool is diagnosed before use through the distribution of its candidates by minimal number of generators,
\[
\grank(C^*)=\log_2\lvert C^*:\Phi(C^*)\rvert,
\]
where $\Phi$ is the Frattini subgroup---by the Burnside basis theorem \cite[Thm.~5.50]{Rotman}, the cardinality of any minimal generating set of $C^*$---together with the count of linear codewords. The value $\grank(C^*)=k$ characterizes the elementary abelian codewords, and its absence, or that of linear codewords, signals a biased generation and an incomplete pool; a check on the size of the clique alone would miss this, since a biased pool still yields a valid, merely smaller, clique. We write $\grank$ rather than the group-theoretic $d(\cdot)$ to avoid a clash with the minimum distance $d$, and speak of the minimal number of generators to avoid confusion with the rank of the binary support in Section~\ref{sec:struct_rk}.

\paragraph{The clique search.} The candidates are the vertices of a compatibility graph, whose edges join the pairs $(C_i^*,C_j^*)$ with $\dP(C_i^*,C_j^*)\ge d$; at $d=2k$ these are the pairs with $C_i^*\cap C_j^*=\{\e\}$, and we call it the disjointness graph. Any clique gives a valid PSC, and the cliques we find give the bounds of Theorems~\ref{thm:main} and~\ref{thm:additional}. Those we report draw entirely on Sources~2 and~3, for reasons examined in Section~\ref{sec:no_linear}. We use the standard ILP formulation of maximum clique, with a binary variable $x_i$ for each candidate:
\[
\max\ \sum_i x_i\quad\text{subject to}\quad x_i+x_j\le 1\ \text{ whenever } \dP(C_i^*,C_j^*)<d,\qquad x_i\in\{0,1\}.
\]
At $d=2k$ two candidates are incompatible exactly when they share a nonidentity element, and the pairwise constraints are aggregated into one constraint for each such element:
\[
\sum_{i:\,g\in C_i^*}x_i\;\le\;1\qquad\text{for each nonidentity } g\in U_n \text{ lying in at least two candidates}.
\]
The integer solutions are the same, but the aggregated form needs far fewer constraints and has a much stronger linear relaxation, which Theorem~\ref{thm:additional} exploits. Most integer programs are solved with CBC (COIN-OR Branch and Cut) through PuLP \cite{Mitchell}, and the linear relaxations with HiGHS \cite{HiGHS}; versions and exceptions are given in the paragraph on reproducibility below.

The formulation is the propelinear counterpart of the standard approach for constant-dimension codes \cite{KohnertKurz}, with one difference: there the search space is reduced by prescribing a group of automorphisms, so that the variables are orbits and the clique problem is weighted, whereas we prescribe no symmetry and search over individual subgroups. A reduction of the same kind would be available---conjugation by the coordinate permutations $(\zerov,\sigma)$ maps nondegenerate subgroups to nondegenerate subgroups and preserves $\dP$---but it would confine the search to codes invariant under the prescribed group, and we have not explored which symmetries, if any, the large cliques admit.

At $(4,4,2)$ the pool is complete, and the ILP over it closes with gap zero. For the larger parameters of Theorem~\ref{thm:main} it is sampled---at $(10,10,5)$ the ambient group alone has $3.7\times 10^{9}$ elements---grown across independent runs and merged, every candidate being revalidated on merging. A large clique is then extracted in two stages: a randomized greedy pass supplies a seed, and an ILP restricted to that seed together with the candidates compatible with a large proportion of it is solved by CBC. Restricting in this way is what makes the program tractable: on the full disjointness graph, with several hundred thousand vertices, CBC does not finish building the model, whereas it handles restricted programs of a few tens of thousands of vertices. For the same reason, compatibility is tested through an element-to-candidate index rather than a pairwise adjacency matrix. By construction the restricted program never returns a clique smaller than its seed, so the procedure can be iterated with a growing subpool and each round is monotone; whether a given round closes to optimality depends on the size of the subpool.

\paragraph{Results.} Table~\ref{tab:results} summarizes the searches behind Theorem~\ref{thm:main}: the size of each candidate pool, how the clique was extracted from it, and the value obtained. The three larger values are the best obtained over the pools reached; they are lower bounds on $\APnd$, not exact maxima.  The reported values are the endpoint of a sequence of monotone improvements, with diminishing gains in the later rounds of the search.

For $(10,10,5)$ the bound rose from $986$ to $3509$ over successive rounds in which the pool was enlarged, merged with revalidation, and re-exploited by ILP over an increasing subpool; the last rounds contributed a few codewords each, against several hundred for the earlier ones. For $(8,8,4)$ the corresponding sequence ran from $849$ to $1298$.  Neither case is provably exhausted, and further
improvements may be possible in both cases; see Question~\ref{q:asymp}.

\begin{table}[H]
\centering
\caption{Computational results for Theorem~\ref{thm:main}.}
\label{tab:results}
\small
\begin{tabular}{cccccc}
\toprule
$(n,d,k)$ & $\Aq(n,d,k)$ & Candidates & Extraction & $\APnd(n,d,k)$ & Factor \\
\midrule
$(4,4,2)$ & $5$  & $252$ (exhaustive) & ILP, gap $0$ & $24$ (exact) & $4.80\times$ \\
$(6,6,3)$ & $9$  & $128\,738$ & greedy $+$ ILP on subpools & $\ge 253$ & $\ge 28.11\times$ \\
$(8,8,4)$ & $17$ & $318\,445$ & greedy $+$ ILP on subpools & $\ge 1298$ & $\ge 76.35\times$ \\
$(10,10,5)$ & $33$ & $511\,049$ & greedy $+$ ILP on subpools & $\ge 3509$ & $\ge 106.33\times$ \\
\bottomrule
\end{tabular}
\end{table}

\paragraph{An upper bound at $(6,6,3)$.} Of the three sampled cases, $(6,6,3)$ is the only one in which the candidates can be enumerated completely, and the enumeration bounds the optimum from above. Every group of order $2^{j+1}$ has a subgroup of index $2$, which is normal, and every subgroup of a nondegenerate subgroup is nondegenerate. The nondegenerate subgroups of order $2^{j+1}$ are therefore obtained, all of them, as $H\cup gH$ with $H$ nondegenerate of order $2^j$, $g\notin H$, $g^2\in H$ and $gHg^{-1}=H$; climbing from the trivial group, this enumerates all nondegenerate subgroups of a given order. In $U_6$ it gives $1308$, $31\,296$ and $137\,160$ nondegenerate subgroups of orders $2$, $4$ and $8$. The first two counts agree with $\iota(6)$ and with the enumeration used for Theorem~\ref{thm:additional}, and the third list contains every candidate of the sampled pool, which thus covers $94\%$ of it. The linear relaxation over the complete list, certified by weak duality as in the proof of Theorem~\ref{thm:additional}, has value $272.89$, a value that CBC reproduces independently, so $\APnd(6,6,3)\le 272$. Unlike the cases with $k=2$, the value of the relaxation is not an integer, so it cannot settle the value on its own, and an ILP over the complete list, run for four hours, did not close the gap between $253$ and $272$.

\paragraph{Verification.} For each clique reported in this paper we verified directly that
\begin{enumerate}[label=(\roman*),leftmargin=*,nosep]
\item every codeword $C_i^*$ is a subgroup of $U_n$ of order $2^k$, by checking closure under multiplication;
\item every codeword is nondegenerate, its projection to $\F_2^n$ being injective;
\item every pairwise intersection satisfies $\lvert C_i^*\cap C_j^*\rvert\le 2^{(2k-d)/2}$, that is, $\dP(C_i^*,C_j^*)\ge d$, which at $d=2k$ means that all intersections equal $\{\e\}$.
\end{enumerate}
At $(10,10,5)$ condition~(iii) amounts to $\binom{3509}{2}=6\,154\,786$ intersections. The verification script is independent of the generation code: it recomputes the product $(x,\sigma)(y,\tau)=(x+\sigma(y),\,\sigma\tau)$ of $U_n$ from its definition, checks that it is associative, and tests (i)--(iii) from first principles,  thereby providing an independent check of the validity of the reported constructions.

\paragraph{Reproducibility.} All computations were carried out in Python~3.14, with most integer linear programs solved by CBC~2.10.3 through PuLP \cite{Mitchell}, the linear relaxations by the interior-point solver of HiGHS~1.15.1 \cite{HiGHS}, and the integer programs over complete lists of cyclic and of spread-compatible candidates (Section~\ref{sec:product}) by the HiGHS~1.12 bundled with SciPy; the code requires Python~3.9 or later. Sampling used fixed pseudo-random seeds, but the generators run for a fixed time budget, so the sampled pools depend on the hardware and rerunning the search yields comparable rather than identical cliques; the exact values, obtained by exhaustive enumeration, are unaffected. The exhaustive enumeration for $(4,4,2)$ and the candidate generation for $(6,6,3)$ ran in minutes on a single core; the largest searches, for $(8,8,4)$ and $(10,10,5)$, used on the order of $10$ and $50$ CPU-hours respectively. The source code, the codeword lists of all cliques in machine-readable form (for the two largest lifted families, the data from which they are rebuilt) and the verification script are available at  \url{https://doi.org/10.5281/zenodo.25084130}, so every reported clique can be verified independently of the generation code. Permutations are written in cycle notation on $\{1,\dots,n\}$ in the paper and in one-line form, with coordinates indexed from $0$, in the deposited files.

\subsection{Complete determination of $\APnd(4,d,k)$}\label{sec:n4_complete}

For $n=4$ the ambient group $U_4$ has only $384$ elements, and its $1659$ subgroups include just $682$ nondegenerate ones of order $2^k$ with $1\le k\le 4$ ($66$, $252$, $276$ and $88$ respectively), so the candidate set is small enough to permit exhaustive analysis. Combining exhaustive enumeration of all nondegenerate subgroups of $U_4$ with integer linear programming, we determine $\APnd(4,d,k)$ \emph{exactly} for all admissible $(d,k)$.

\begin{theorem}\label{thm:n4_complete}
For $n=4$, the exact values of $\APnd(4,d,k)$ are as follows:
\[
\begin{array}{c|ccccc}
d \backslash k & 0 & 1 & 2 & 3 & 4 \\
\hline
1,2 & 1 & 66 & 252 & 276 & 88 \\
3,4 & 1 & 1 & 24 & 46 & 17 \\
5,6 & 1 & 1 & 1 & 8 & 5 \\
7,8 & 1 & 1 & 1 & 1 & 2 \\
\end{array}
\]
\end{theorem}

\begin{proof}
Each entry with $2<d\le 2k$ is the optimum of an ILP over the complete list of nondegenerate subgroups of order $2^k$, solved by CBC with optimality gap $0$. Consecutive distances give the same entry because $\dP$ takes only even values: for subgroups of order $2^k$ one has $\dP=2k-2\log_2\lvert C_i^*\cap C_j^*\rvert$, and Lagrange forces the intersection to have order a power of $2$. The same identity gives $\dP\le 2k$, so the entries with $d>2k$ equal $1$ for want of a second codeword; the bound is attained for $1\le k\le 4$, as the diagonal $d=2k$ of the table shows. For $d\le 2$ the distance condition is vacuous (Remark~\ref{rem:d2_vacuous}), and the entry is the number of nondegenerate subgroups of order $2^k$.
\end{proof}

\begin{remark}[Reading the extremes of the table]\label{rem:d2_vacuous}
The first row of Theorem~\ref{thm:n4_complete} is degenerate. For $d=2$ the threshold reads $\lvert C_i^*\cap C_j^*\rvert\le 2^{k-1}$, which any two distinct subgroups of order $2^k$ satisfy, so the distance condition is vacuous and $\APnd(4,2,k)$ is simply the number of nondegenerate subgroups of order $2^k$. The same holds in the subspace case, where $\Aq(4,2,k)=\binom{4}{k}_2$, so the ratio in this row measures the size of the candidate set rather than a packing advantage. At $k=4$, in particular, all $88$ subgroups have support $\F_2^4$, forced by nondegeneracy, and fall into $14$ conjugacy classes under $U_4$: the entry counts propelinear structures on a single support. The column $k=0$ is trivial in the same way: the only subgroup of order $1$ is $\{\e\}$, so every entry equals $1$, as does every ratio. The diagonal $d=2k$ of the table illustrates Theorem~\ref{thm:singleton}: the values $66$, $24$, $8$, $2$ for $k=1,2,3,4$ decrease, as the chain requires.
\end{remark}

Table~\ref{tab:n4_subspace} gives the corresponding subspace values and the resulting improvement factors. The largest, $88\times$ at $(4,2,4)$, lies in the first row, where the distance condition is vacuous (Remark~\ref{rem:d2_vacuous}). Where the constraint bites, the largest is $46\times$ at $(4,4,3)$, and there $\Aq=1$ records a metric obstruction rather than a shortage of objects: the $15$ subspaces of dimension $3$ exist, but any two have $\dS\le 2$. Propelinear codewords escape it mainly through their permutations: two of them meet only where vector and permutation both agree, so they can be far apart even when their supports are not. The $276$ nondegenerate subgroups of order $8$ in $U_4$ are spread over $27$ supports, the $15$ subspaces and $12$ nonlinear codes, and the optimum draws on both mechanisms of Section~\ref{sec:support}: its $46$ codewords outnumber the $27$ supports, so several structures share a support, and the nonlinear supports are indispensable, since the ILP restricted to the subspace supports reaches only $42$.

\begin{table}[H]
\centering
\caption{
Subspace optima \cite{Bayreuth} and improvement factors for $n=4$ (left and right, respectively).
}
\label{tab:n4_subspace}
\begin{minipage}{0.38\textwidth}\centering
$\begin{array}{c|ccccc}
d \backslash k & 0 & 1 & 2 & 3 & 4 \\ \hline
1,2 & 1 & 15 & 35 & 15 & 1 \\
3,4 & 1 & 1 & 5 & 1 & 1 \\
\end{array}$
\end{minipage}%
\begin{minipage}{0.6\textwidth}\centering
$\begin{array}{c|ccccc}
d \backslash k & 0 & 1 & 2 & 3 & 4 \\ \hline
1,2 & 1.0\times & 4.4\times & 7.2\times & 18.4\times & 88.0\times \\
3,4 & 1.0\times & 1.0\times & 4.8\times & \mathbf{46.0\times} & 17.0\times \\
\end{array}$
\end{minipage}
\end{table}

For $d\geq 5$, we have $A_2(4,d,k)=1$. More generally, $\dS$ between $k$-dimensional subspaces of $\F_2^4$ is at most $2\min(k,4-k)$, so every entry with $d>2\min(k,4-k)$ lies where the subspace setting is trivial. 
In the table of Theorem~\ref{thm:n4_complete}, this includes the values $46$ and $8$ at $k=3$, and the entire column at $k=4$.

 The distances $d\ge 5$ of the last two rows exceed the length, which no subspace distance can do (Section~\ref{sec:distance}), so the lower-right corner of the table is visible only in the propelinear setting. At its extreme, $\APnd(4,8,4)=2$, the two codewords necessarily share the support $\F_2^4$ and are separated by their permutations alone. There are $192$ pairs of candidates at distance $8$; Table~\ref{tab:484} lists one of them, writing $\pi_v$ in cycle notation on $\{1,2,3,4\}$.

\begin{table}[H]
\centering
\caption{  Two codewords realizing $\APnd(4,8,4)=2$.}

\label{tab:484}
\begin{tabular}{ccc@{\qquad}ccc}
\toprule
$v$ & $\pi_v$ in $C_1^*$ & $\pi_v$ in $C_2^*$ & $v$ & $\pi_v$ in $C_1^*$ & $\pi_v$ in $C_2^*$ \\
\midrule
$0000$ & $\mathrm{id}$ & $\mathrm{id}$ & $1000$ & $(1\,2\,3\,4)$ & $\mathrm{id}$ \\
$0001$ & $(1\,4\,3\,2)$ & $(2\,3)$ & $1001$ & $(1\,2)(3\,4)$ & $(2\,3)$ \\
$0010$ & $(2\,4)$ & $\mathrm{id}$ & $1010$ & $(1\,4)(2\,3)$ & $\mathrm{id}$ \\
$0011$ & $(1\,3)(2\,4)$ & $(2\,3)$ & $1011$ & $(1\,3)$ & $(2\,3)$ \\
$0100$ & $(1\,3)$ & $\mathrm{id}$ & $1100$ & $(1\,3)(2\,4)$ & $\mathrm{id}$ \\
$0101$ & $(1\,4)(2\,3)$ & $(2\,3)$ & $1101$ & $(2\,4)$ & $(2\,3)$ \\
$0110$ & $(1\,2)(3\,4)$ & $\mathrm{id}$ & $1110$ & $(1\,4\,3\,2)$ & $\mathrm{id}$ \\
$0111$ & $(1\,2\,3\,4)$ & $(2\,3)$ & $1111$ & $\mathrm{id}$ & $(2\,3)$ \\
\bottomrule
\end{tabular}
\end{table}

Both codewords are nonlinear, in markedly different ways. In $C_2^*$ the assignment $v\mapsto\pi_v$ is a homomorphism $(\F_2^4,+)\to S_4$ with image $\{\mathrm{id},(2\,3)\}$, namely $\pi_v=(2\,3)^{v_4}$---the mildest departure from linearity that a nondegenerate codeword of order $16$ admits---and yet $C_2^*$ is already nonabelian, isomorphic to $D_4\times\Z_2$. In $C_1^*$ the assignment is not a homomorphism of $(\F_2^4,+)$: its image, of order $8$, contains $4$-cycles, whereas every homomorphic image of $(\F_2^4,+)$ has exponent $2$. Here $C_1^*\cong SD_{16}$, the semidihedral group of order $16$. Both isomorphism types were confirmed by explicit isomorphisms. A single support thus carries structures ranging from a twist by one coordinate, homomorphic for the addition of $\F_2^4$, to an assignment that is a homomorphism only for the operation~\eqref{eq:propop}, and the two extremes already lie at maximal distance from each other.

\subsection{Further parameter sets}\label{sec:additional}

Theorem~\ref{thm:main} addresses the parameters $(2k,2k,k)$, in which the subspace optimum is attained by a Desarguesian spread. We consider eight further parameter triples for which $\Aq(n,d,k)$ is known exactly \cite{Bayreuth}: a sequence with $k=2$ determined exactly by exhaustive enumeration, cases with $k\nmid n$ where no spread exists, a case with $k$ small relative to $n$, and a case with $d<2k$; for $k\ge 3$ we apply the search of Section~\ref{sec:search}. Table~\ref{tab:additional} sets the values of Theorem~\ref{thm:additional} against the subspace optima and records, for each case, the improvement factor, the regime and whether $k$ divides $n$.

\begin{theorem}\label{thm:additional}
The following values and lower bounds hold:
\[
\APnd(5,4,2) \;=\; 130,\qquad
\APnd(6,4,2) \;=\; 571,\qquad
\APnd(7,4,2) \;=\; 3024,\qquad
\APnd(8,4,2) \;=\; 15060,
\]
\[
\APnd(6,4,3) \;\ge\; 4858,\qquad
\APnd(7,6,3) \;\ge\; 952,\qquad
\APnd(9,6,3) \;\ge\; 20036,\qquad
\APnd(9,8,4) \;\ge\; 2619,
\]
while $\Aq(5,4,2)=9$, $\Aq(6,4,2)=21$, $\Aq(7,4,2)=41$, $\Aq(8,4,2)=85$, $\Aq(6,4,3)=77$, $\Aq(7,6,3)=17$, $\Aq(9,6,3)=73$ and $\Aq(9,8,4)=33$ \cite{Bayreuth}.
\end{theorem}

\begin{proof}
For $k=2$ every subgroup of order $4$ is either cyclic or elementary abelian, so it is generated by one element of order $4$ or by two commuting involutions, and the subgroups of $U_n$ of that order can be enumerated exhaustively: this yields $2\,700$, $31\,296$, $373\,352$ and $4\,812\,480$ nondegenerate subgroups at $n=5,\dots,8$. Each value is then established by matching bounds, using the aggregated formulation of the ILP described in Section~\ref{sec:compresults}; write $A$ for its constraint matrix, with one row for each nonidentity element of $U_n$ lying in at least two candidates. For the lower bound, the ILP over the complete list---or, at $n=8$, where the full program is too large for the solver to build, over a subpool of $500\,000$ candidates---yields a clique. For the upper bound, the linear relaxation over the complete list is solved by an interior-point method and, to make it independent of the solver's tolerances, certified by weak duality: the returned row duals $y\ge 0$ complete to the explicitly dual-feasible pair $(y,z)$ with $z=\max(\mathbf{0},\mathbf{1}-A^{\mathsf T}y)$, whose value $\mathbf{1}^{\mathsf T}y+\mathbf{1}^{\mathsf T}z$ bounds the optimum. In all four cases the two bounds coincide, so the relaxation has no integrality gap. For $n\le 7$ the ILP also proves optimality on its own, so the relaxation provides an independent second certificate; at $n=8$ it is the only one.

For $k\ge 3$ the values are lower bounds obtained by ILP over sampled pools. At $(6,4,3)$ the complete list of candidates is in fact known, the same $137\,160$ subgroups enumerated for $(6,6,3)$ in Section~\ref{sec:verification}, but below maximum distance the program needs one constraint for each incompatible pair of candidates, and we have not run it over the complete list. At $(9,6,3)$ and $(9,8,4)$ the restricted program does close---at $(9,6,3)$ its relaxation has value $20036.5$---so the values are optimal over the subpools considered, though not over the pools of $432\,038$ and $278\,052$ candidates from which they were drawn.
\end{proof}

\begin{table}[H]
\centering
\caption{  Comparison of propelinear and subspace code sizes for the parameters of Theorem~\ref{thm:additional}}
\label{tab:additional}
\begin{tabular}{cccccc}
\toprule
$(n,d,k)$ & $\Aq$ & $\APnd$ & Factor & Regime & $k\mid n$ \\
\midrule
$(5,4,2)$ & $9$ & $130$ (exact) & $14.44\times$ & $d=2k$ & no \\
$(6,4,2)$ & $21$ & $571$ (exact) & $27.19\times$ & $d=2k$ & yes \\
$(7,4,2)$ & $41$ & $3024$ (exact) & $73.76\times$ & $d=2k$ & no \\
$(8,4,2)$ & $85$ & $15060$ (exact) & $177.18\times$ & $d=2k$ & yes \\
$(6,4,3)$ & $77$ & $\ge 4858$ & $\ge 63.09\times$ & $d<2k$ (sub-max) & yes \\
$(7,6,3)$ & $17$ & $\ge 952$ & $\ge 56.00\times$ & $d=2k$ & no \\
$(9,6,3)$ & $73$ & $\ge 20036$ & $\mathbf{\ge 274.47\times}$ & $d=2k$ & yes \\
$(9,8,4)$ & $33$ & $\ge 2619$ & $\ge 79.36\times$ & $d=2k$ & no \\
\bottomrule
\end{tabular}
\end{table}

\paragraph{The sequence with $k=2$.} The four cases with $k=2$, preceded by $(4,4,2)$ of Theorem~\ref{thm:main}, vary only in $n$: with $d=4$ and codewords of order $4$ throughout, the improvement factor runs
\[
4.80\times,\qquad 14.44\times,\qquad 27.19\times,\qquad 73.76\times,\qquad 177.18\times
\]
at $n=4,\dots,8$. Unlike the sequence of Theorem~\ref{thm:main}, where $n$ and $k$ grow together, the comparison is like for like, and since all five values are exact the growth is measured rather than estimated. The sequence also marks the frontier of the method: at $n=8$ only the relaxation certifies the value, and at $n=9$, with $\lvert U_9\rvert\approx 1.9\times 10^{8}$, the enumeration itself is beyond our reach. Through Theorem~\ref{thm:singleton}, the exact value at $n=8$ also bounds $\APnd(8,8,4)$ from above (Table~\ref{tab:packing}).

\paragraph{From $(8,8,4)$ to $(9,8,4)$.} The set $(9,8,4)$ adds one coordinate to $(8,8,4)$. The clique roughly doubles, from $1298$ to $2619$, but so does the subspace optimum, from $17$ to $33$, and the factor barely moves, from $76.35\times$ to $79.36\times$. At $k=2$, by contrast, the corresponding step from $(4,4,2)$ to $(5,4,2)$ triples the factor; but $2619$ comes from a pool of $278\,052$ candidates in a group $18$ times larger than $U_8$, so this step is sampled far more sparsely, and we draw no conclusion from it about how $n$ and $k$ interact.

\paragraph{Cases with $k\nmid n$.} At $(5,4,2)$, $(7,4,2)$, $(7,6,3)$ and $(9,8,4)$ no spread exists, and the subspace optimum is attained by maximum partial spreads---for instance $\Aq(7,6,3)=17$, the largest partial plane spread in $\mathrm{PG}(6,2)$. The gain is as large as in the spread regime: $\APnd(5,4,2)=130$ and $\APnd(7,4,2)=3024$ are exact, and $\APnd(7,6,3)$ lies in $[952,\,3024]$, the upper end by Theorem~\ref{thm:singleton}. At $(9,8,4)$ the factor is essentially that of $(8,8,4)$, where a spread exists. The propelinear advantage is therefore not contingent on the availability of a spread.

\paragraph{Small $k$ relative to $n$.} Among the cases with $k\ge 3$, $(9,6,3)$ is the only one with $k\mid n$ and $n>2k$. There $\APnd(9,6,3)\ge 20036$ against $\Aq(9,6,3)=73$, a factor of $274.47\times$, the largest we report. The factor should not be read alongside the sequence of Theorem~\ref{thm:main}: a codeword of order $8$ occupies $7$ nonidentity elements of $U_n$ against $31$ for one of order $32$, and part of the gain is this arithmetic. Against the ceiling $\iota(9)=166\,372$ of Proposition~\ref{prop:refined_packing}, the clique reaches $12\%$.

\paragraph{Sub-maximum regime.} For $(6,4,3)$, with $d=4<2k=6$, codewords may share a subgroup of order $2$. The bound $\APnd(6,4,3)\ge 4858$ exceeds $\Aq(6,4,3)=77$ by more than $63\times$, and relaxing the distance increases the observed improvement factor: passing from $d=6$ to $d=4$ at $n=6$, $k=3$ multiplies the subspace optimum by $8.56$ and the propelinear bound by $19.20$, so the factor rises from $28.11\times$ to $63.09\times$. Part of the reason is arithmetic: two subspace codewords may now share one of the $63$ projective points of $\F_2^6$, two propelinear codewords one of the $\iota(6)=1308$ involutions of $U_6$ with nonzero vector part.

\begin{conjecture}\label{conj:submax}
The strict improvement $\APnd(n,d,k)>\Aq(n,d,k)$ persists for all parameter triples $(n,d,k)$ with $n\ge 4$, $2\le k\le n$ and $2\le d\le 2k$, regardless of whether $k\mid n$ or $d=2k$.
\end{conjecture}

The restriction $n\ge 4$ cannot be dropped: two codewords at distance $2k$ meet only in $\e$, so their product set requires $2^{2k}\le\lvert U_n\rvert=2^n\,n!$, which fails at $(2,4,2)$ and $(3,6,3)$, where indeed $\APnd=\Aq=1$. For $n\ge 4$ one has $2^n\le n!$, so the obstruction disappears for every $k\le n$, and every entry of Theorem~\ref{thm:n4_complete} in the range of the conjecture is strict. Theorem~\ref{thm:cyclic} settles further cases.

For $k=2$ the conjecture holds for every $n\ge 4$: at $d=2$ every subgroup counts (Remark~\ref{rem:d2_vacuous}), and the nonlinear ones come on top of the linear ones, while at $d=3,4$ the term $m=0$ of $J_2(n)$ alone, coming from the $2^{n-1}-1$ involutions $(s,\id)$ with $s\ne\zerov$ of even weight, gives $\APnd(n,4,2)\ge 2^{n-1}-1>(2^n-1)/3\ge\Aq(n,4,2)$. For each fixed $k\ge 3$ it holds at $d=2k$ for all sufficiently large $n$, by Corollary~\ref{cor:unbounded}.

\subsection{A product construction: strict improvement beyond the reach of direct search}\label{sec:product}

Call a nondegenerate codeword $C^*\le U_n$ \emph{spread-compatible} if $\pi_v\ne\id$ for all nonzero $v\in\supp(C^*)$. The condition should not be confused with the one defining \emph{full propelinear} codes \cite{ArmarioBaileraEgan,RifaSuarez}, in which $\pi_v$ moves every coordinate for every $v$ other than $\zerov$ and the all-ones vector $\mathbf{1}$, while $\pi_{\mathbf{1}}=\id$ if $\mathbf{1}\in\supp(C^*)$: neither condition implies the other, and only the first is needed here. The name is justified by the following characterization, which also explains, in Section~\ref{sec:no_linear}, why linear codewords are absent from the cliques; here it is used constructively, to lift codewords found by the search to twice the length.

\begin{proposition}[Compatibility condition with the spread]\label{prop:spread_compat}
Let $\{\widetilde V_1,\ldots,\widetilde V_s\}$ be the linear codewords associated to a spread of $\F_2^n$ into $k$-dimensional subspaces, and let $C^*\le U_n$ be a nondegenerate codeword of order $2^k$. Then $\dP(C^*,\widetilde V_i)\ge 2k$ for every $i$ if and only if $C^*$ is spread-compatible.
\end{proposition}

\begin{proof}
Since $C^*$ and $\widetilde V_i$ both have order $2^k$, $\dP(C^*,\widetilde V_i)\ge 2k$ holds exactly when $\widetilde V_i\cap C^*=\{\e\}$. The intersection $\widetilde V_i\cap C^*$ consists of the pairs $(v,\id)$ with $v\in V_i\cap\supp(C^*)$ and $\pi_v=\id$. Since the sets $V_i\setminus\{\zerov\}$ partition $\F_2^n\setminus\{\zerov\}$, the union of these intersections over all $i$ is $\{(v,\id):v\in\supp(C^*),\ \pi_v=\id\}$, and every one of them is trivial exactly when $\pi_v=\id$ holds only for $v=\zerov$.
\end{proof}

\begin{proposition}[Product--spread construction]\label{prop:prodspread}
Let $k\mid n$, and suppose $U_n$ contains $m$ pairwise disjoint spread-compatible codewords of order $2^k$. Then
\[
\APnd(2n,\,4k,\,2k)\;\ge\;\frac{2^{2n}-1}{2^{2k}-1}\;+\;m .
\]
\end{proposition}

\begin{proof}
Write elements of $\F_2^{2n}$ as concatenations $(u\,|\,v)$ with $u,v\in\F_2^n$, and for $\sigma,\tau\in S_n$ let $\sigma\oplus\tau\in S_{2n}$ act as $\sigma$ on the first $n$ coordinates and as $\tau$ on the last $n$. The block map
\[
\beta\colon U_n\times U_n\longrightarrow U_{2n},\qquad
\beta\big((u,\sigma),(v,\tau)\big)=\big((u\,|\,v),\,\sigma\oplus\tau\big),
\]
is an injective group homomorphism: since $(\sigma\oplus\tau)(u'\,|\,v')=(\sigma(u')\,|\,\tau(v'))$ and $(\sigma\oplus\tau)(\sigma'\oplus\tau')=\sigma\sigma'\oplus\tau\tau'$, the product of two images is the image of the componentwise product. Let $C_1^*,\dots,C_m^*$ be pairwise disjoint spread-compatible codewords of order $2^k$ and set $D_i^*=\beta(C_i^*\times C_i^*)\le U_{2n}$, a subgroup of order $2^{2k}$. The projection of $D_i^*$ to $\F_2^{2n}$ maps $\beta\big((u,\sigma),(v,\tau)\big)$ to $(u\,|\,v)$ and is injective because $C_i^*$ is nondegenerate; hence $D_i^*$ is nondegenerate, with $\supp(D_i^*)=\supp(C_i^*)\times\supp(C_i^*)$. Moreover $D_i^*$ is itself spread-compatible: $\sigma\oplus\tau=\id$ forces $\sigma=\tau=\id$, hence $u=v=\zerov$ because $C_i^*$ is spread-compatible. For $i\ne j$, since $\beta$ is injective, the intersection $D_i^*\cap D_j^*=\beta\big((C_i^*\cap C_j^*)\times(C_i^*\cap C_j^*)\big)$ is trivial. Finally, since $2k\mid 2n$, the Desarguesian spread of $\F_2^{2n}$ into $2k$-dimensional subspaces \cite{Hirschfeld} provides $(2^{2n}-1)/(2^{2k}-1)$ pairwise disjoint linear codewords, and each $D_i^*$ is disjoint from every one of them: a common element other than the identity would have trivial permutation component, contradicting that $D_i^*$ is spread-compatible (Proposition~\ref{prop:spread_compat}). The union of the spread codewords and the $D_i^*$ is therefore a family of $\frac{2^{2n}-1}{2^{2k}-1}+m$ subgroups of order $2^{2k}$ with pairwise trivial intersection, i.e., pairwise $\dP=4k$.
\end{proof}

Spread-compatibility is preserved by the lift, as the proof shows, and this is what allows the construction to be iterated in Corollary~\ref{cor:tower}. The full propelinear condition is not: for $(u,\sigma)\in C_i^*$ with $u\ne\zerov$, the element $\beta\big((u,\sigma),\e\big)=\big((u\,|\,\zerov),\sigma\oplus\id\big)$ of $D_i^*$ fixes the last $n$ coordinates, although $(u\,|\,\zerov)$ is neither $\zerov$ nor $\mathbf{1}$.

\begin{corollary}\label{cor:n16}
Applying Proposition~\ref{prop:prodspread} to the three larger parameter sets of Theorem~\ref{thm:main} yields
\[
\APnd(12,12,6)\ge 284,\qquad \APnd(16,16,8)\ge 1251,\qquad \APnd(20,20,10)\ge 3683,
\]
strict improvements over $\Aq(12,12,6)=65$, $\Aq(16,16,8)=257$ and $\Aq(20,20,10)=1025$ 
by factors of $4.37$, $4.87$ and $3.59$ respectively; the subspace values are exact, since $k\mid n$ in each case and a spread then attains $\Aq$ \cite{Hirschfeld}.
\end{corollary}

\begin{proof}
At $(6,6,3)$ the complete list of candidates of Section~\ref{sec:verification} contains $20\,520$ spread-compatible codewords, of which $219$ are pairwise disjoint, while the certified linear relaxation over that list allows at most $225$; at $(8,8,4)$ and $(10,10,5)$ the sampled pools described in Section~\ref{sec:compresults} contain $994$ and $2658$ pairwise disjoint spread-compatible codewords. Each count was obtained by ILP stopped at a time limit, hence is a lower bound on the maximum available---which is all Proposition~\ref{prop:prodspread} requires. Proposition~\ref{prop:prodspread} gives $\APnd(12,12,6)\ge 65+219=284$ (with $n=6$, $k=3$), $\APnd(16,16,8)\ge 257+994=1251$ ($n=8$, $k=4$), and $\APnd(20,20,10)\ge 1025+2658=3683$ ($n=10$, $k=5$). All three resulting families were verified exhaustively: every codeword is a closed nondegenerate subgroup of the correct order, and all pairs---$40\,186$, $781\,875$ and $6\,780\,403$ respectively---intersect trivially. The family at $(12,12,6)$ is deposited in the repository; the two larger ones are not, because of their size, but the spread-compatible codewords of all three base cases are, together with a script that rebuilds the lifted families from them and repeats these checks.
\end{proof}

\begin{corollary}\label{cor:tower}
For every $j\ge 0$,
\[
\begin{gathered}
\APnd\big(12\cdot 2^{j},\,12\cdot 2^{j},\,6\cdot 2^{j}\big)\ge\Aq(\,\cdot\,)+219,\qquad
\APnd\big(16\cdot 2^{j},\,16\cdot 2^{j},\,8\cdot 2^{j}\big)\ge\Aq(\,\cdot\,)+994,\\
\APnd\big(20\cdot 2^{j},\,20\cdot 2^{j},\,10\cdot 2^{j}\big)\ge\Aq(\,\cdot\,)+2658,
\end{gathered}
\]
where $\Aq(\,\cdot\,)$ denotes the subspace optimum at the same parameters. In particular, the strict improvement over the subspace optimum persists along infinite families of parameter sets of the form $(2k,2k,k)$, the regime of Theorem~\ref{thm:main}.
\end{corollary}

\begin{proof}
Let $(n_0,k_0,m)$ be $(6,3,219)$, $(8,4,994)$ or $(10,5,2658)$, and put $n_j=n_0 2^j$ and $k_j=k_0 2^j$, so that the three families of the statement are the parameters $(2n_j,4k_j,2k_j)$. We show by induction on $j$ that $U_{n_j}$ contains $m$ pairwise disjoint spread-compatible codewords of order $2^{k_j}$; Proposition~\ref{prop:prodspread}, applied with $n=n_j$ and $k=k_j$, then gives the bound at level $j$. For $j=0$ these are the codewords used in Corollary~\ref{cor:n16}. If they exist at level $j$, the proof of Proposition~\ref{prop:prodspread} shows that their lifts $D_i^*$ are $m$ pairwise disjoint spread-compatible codewords of order $2^{2k_j}=2^{k_{j+1}}$ in $U_{2n_j}=U_{n_{j+1}}$, which is the claim at level $j+1$; for the first step we have also verified this computationally at each of the three bases. Only these $m$ codewords are carried from one level to the next: the members of the spread are linear, hence not spread-compatible, so each level adds a new spread to the same number $m$ of lifted codewords.
\end{proof}

The improvement factor achieved by this construction tends to $1$, since the number of lifted codewords stays fixed while the spread term grows, so Question~\ref{q:asymp}, on the growth of the ratio, is unaffected; the starting point is nevertheless well above the subspace bound, the three lifts of Corollary~\ref{cor:n16} improving on it by factors between $3.59$ and $4.87$. We stress that Corollaries~\ref{cor:n16} and~\ref{cor:tower}, together with the construction of Section~\ref{sec:cyclic}, are the only constructions in this paper at lengths beyond the direct reach of our search machinery: $\lvert U_{16}\rvert=2^{16}\cdot 16!\approx 1.4\times 10^{18}$, so sampling order-$256$ subgroups directly is hopeless, and the algebraic lift is what converts the computed $(8,8,4)$ data into results at $n=16$ and beyond. Any future increase in the number of pairwise disjoint spread-compatible codewords at the base parameters propagates verbatim through Corollaries~\ref{cor:n16} and~\ref{cor:tower}. We return to the significance of the parameter set $(16,16,8)$ in Section~\ref{sec:operational}.

\begin{remark}[The lift doubles $\grank$]\label{rem:grank_lift}
The lifted codewords constructed in the proof of Proposition~\ref{prop:prodspread} satisfy $D_i^*=\beta(C_i^*\times C_i^*)\cong C_i^*\times C_i^*$, so $\grank(D_i^*)=2\grank(C_i^*)$: the lift doubles the minimal number of generators along with the order. Additivity holds because $\Phi(G)=G'G^2$ for a finite $2$-group, and both $G'$ and $G^2$ are computed componentwise in a direct product, so $\Phi(G\times H)=\Phi(G)\times\Phi(H)$; the Burnside basis theorem then gives $\grank(G\times H)=\grank(G)+\grank(H)$. Iterating, the $j$-th level of the tower of Corollary~\ref{cor:tower}, reached after $j+1$ lifts, carries codewords with $2^{j+1}\grank(C_i^*)$ generators. In particular the $(16,16,8)$ family of Corollary~\ref{cor:n16} contains no two-generated codeword: none of the $994$ spread-compatible codewords at $(8,8,4)$ is cyclic---their generator counts are $710$, $264$ and $20$ at $\grank=2,3,4$---so every lifted codeword has $\grank\ge 4$, and the $257$ spread members are $8$-dimensional subspaces with $\grank=8$. This is relevant to the cost accounting of Section~\ref{sec:operational}.
\end{remark}

\subsection{Cyclic codewords and the order of growth}\label{sec:cyclic}

The product construction yields infinite families for which the achieved improvement factor tends to $1$.

Cyclic codewords behave very differently: for every fixed $k$ they reach, as $n$ grows, a fixed fraction of the upper bound of Proposition~\ref{prop:refined_packing}, and so determine $\APnd(n,2k,k)$ up to a constant factor. This rests on a simple observation: a cyclic $2$-group has a unique involution, so cyclic codewords are separated as soon as their involutions differ, and the involutions that arise can be counted exactly. Write $N(n,j)=n!/\bigl((n-2j)!\,2^j\,j!\bigr)$ for the number of involutions of $S_n$ with exactly $j$ transpositions, the identity included for $j=0$, and $W_h(f)$ for the number of vectors of $\F_2^f$ whose weight is a multiple of $h$; in what follows, $f$ will be the number of fixed points of an involution.

\begin{theorem}[Cyclic codewords]\label{thm:cyclic}
Let $k\ge 1$ and $h=2^{k-1}$.
\begin{enumerate}[label=\textup{(\alph*)},leftmargin=*]
\item A cyclic subgroup of $U_n$ of order $2^k$ is nondegenerate if and only if its unique involution has nonzero vector part.
\item An involution $(s,\tau)\in U_n$ is the $h$-th power of an element of order $2^k$ if and only if the number of transpositions of $\tau$ and the weight of $s$ on the fixed points of $\tau$ are both multiples of $h$.
\item The largest code with parameters $(n,2k,k)$ all of whose codewords are cyclic has exactly
\[
J_k(n)\;=\;\sum_{m\ge 0}N(n,mh)\bigl(2^{mh}\,W_h(n-2mh)-1\bigr)
\]
codewords. In particular $\APnd(n,2k,k)\ge J_k(n)$.
\end{enumerate}
\end{theorem}

\begin{proof}
(a) We first show that a subgroup $H\le U_n$ is nondegenerate if and only if $\e$ is its only element with zero vector part. If $(\zerov,\sigma)\in H$ with $\sigma\ne\id$, then $(\zerov,\sigma)$ and $\e=(\zerov,\id)$ are distinct elements with the same vector part, so $H$ is degenerate. Conversely, if $(x,\sigma)$ and $(x,\sigma')$ are distinct elements of $H$ with the same vector part, then $\sigma\ne\sigma'$ and
\[
(x,\sigma)^{-1}(x,\sigma')=(\sigma^{-1}(x),\sigma^{-1})(x,\sigma')=\bigl(\sigma^{-1}(x)+\sigma^{-1}(x),\,\sigma^{-1}\sigma'\bigr)=(\zerov,\sigma^{-1}\sigma')
\]
is an element of $H$ other than $\e$ with zero vector part. The elements of $H$ with zero vector part form the subgroup $H\cap(\{\zerov\}\times S_n)$. If $H$ is cyclic of order $2^k$, this subgroup is nontrivial exactly when it contains the unique involution of $H$, since every nontrivial subgroup of a cyclic $2$-group contains it. Hence $H$ is nondegenerate if and only if its involution has nonzero vector part.

(b) Let $g=(x,\sigma)\in U_n$. By induction on $i$, using $g^{i+1}=g^ig$,
\[
g^i=(s_i,\sigma^i),\qquad s_i=\sum_{u<i}\sigma^u(x).
\]
Each $\sigma^u$ maps every cycle of $\sigma$ onto itself, so the restriction of $s_i$ to a cycle of $\sigma$ depends only on the restriction of $x$ to that cycle, and $s_i$ can be computed cycle by cycle.

Suppose first that $g$ has order $2h$, and put $(s,\tau)=g^h$, so that $\tau=\sigma^h$. Since $\sigma^{2h}=\id$, every cycle of $\sigma$ has length dividing $2h$. On a cycle of length $2h$, with points $c_u=\sigma^u(c_0)$ for $0\le u<2h$, the permutation $\tau$ is the product of the $h$ transpositions $(c_u\;c_{u+h})$ with $0\le u<h$; on a cycle of length dividing $h$ it is the identity. The transpositions of $\tau$ therefore come in groups of $h$, one for each cycle of $\sigma$ of length $2h$, and the fixed points of $\tau$ are the points on the cycles of length dividing $h$. Consider such a cycle, of length $\ell$, and let $p\in\F_2$ be the parity of the weight of $x$ on it. Every coordinate of $\sum_{u<\ell}\sigma^u(x)$ on the cycle is the sum of all the coordinates of $x$ on it, that is, $p$; and since $\sigma^\ell$ is the identity on the cycle, the restriction of $s=s_h$ to it is $h/\ell$ times this constant vector. As $h/\ell$ is a power of $2$, $s$ vanishes on the cycle when $\ell<h$ and is constant, equal to $p$, when $\ell=h$. The weight of $s$ on the fixed points of $\tau$ is therefore $h$ times the number of cycles of length $h$ with $p=1$, and both numbers in (b) are multiples of $h$.

Conversely, let $(s,\tau)$ be an involution satisfying both conditions, so that $\tau^2=\id$ and $\tau(s)=s$, as in the proof of Proposition~\ref{prop:refined_packing}. We first build $\sigma$ with $\sigma^h=\tau$. By the first condition the transpositions of $\tau$ can be grouped into blocks of $h$; replace each block $(a_1\,b_1)\cdots(a_h\,b_h)$ by the $2h$-cycle $(a_1\,\cdots\,a_h\;b_1\,\cdots\,b_h)$, whose $h$-th power is that block. By the second condition the fixed points of $\tau$ at which $s$ equals $1$ can be split into sets of $h$; make each of them an $h$-cycle, whose $h$-th power is the identity. Fix the remaining points, the fixed points of $\tau$ at which $s$ vanishes. The resulting permutation $\sigma$ satisfies $\sigma^h=\tau$.

Next we choose $x$, cycle by cycle, so that $s_h=s$. Write $e_c$ for the $c$-th standard basis vector of $\F_2^n$, so that $\sigma(e_c)=e_{\sigma(c)}$, and in each cycle of $\sigma$ choose a first point $c_0$ and write $c_u=\sigma^u(c_0)$, with indices modulo the length of the cycle. On a $2h$-cycle, $\tau$ exchanges $c_j$ and $c_{j+h}$ and fixes $s$, so the restriction of $s$ is $\sum_{j\in J}(e_{c_j}+e_{c_{j+h}})$ for some $J\subseteq\{0,\dots,h-1\}$; put $x=\sum_{j\in J}(e_{c_j}+e_{c_{j+1}})$ there, so that on that cycle
\[
s_h=\sum_{j\in J}\,\sum_{u<h}\bigl(e_{c_{j+u}}+e_{c_{j+u+1}}\bigr)=\sum_{j\in J}\bigl(e_{c_j}+e_{c_{j+h}}\bigr)=s,
\]
the inner sum telescoping. On an $h$-cycle put $x=e_{c_0}$; then $s_h=\sum_{u<h}e_{c_u}$ is constant $1$ there, as $s$ is. At the remaining points put $x=\zerov$; since $\sigma$ fixes them, $s_h$ vanishes there, as $s$ does. Hence $g=(x,\sigma)$ satisfies $g^h=(s_h,\sigma^h)=(s,\tau)$. As $(s,\tau)$ is an involution, $g^{2h}=\e$ while $g^h\ne\e$, so the order of $g$, a divisor of $2h=2^k$ that does not divide $h$, is $2h$.

(c) Let $C^*$ and $D^*$ be cyclic subgroups of $U_n$ of order $2^k$, with involutions $t$ and $t'$. If $t=t'$, then $C^*\cap D^*$ contains it. Conversely, a nontrivial intersection $C^*\cap D^*$ is a subgroup of both, hence contains $t$ and $t'$, and being cyclic it has only one involution, so $t=t'$. Thus $C^*$ and $D^*$ are disjoint exactly when $t\ne t'$, and a code with parameters $(n,2k,k)$ all of whose codewords are cyclic is a family of cyclic codewords with pairwise distinct involutions. The involution of a cyclic codeword $\langle g\rangle$ of order $2^k$ is $g^h$, so it satisfies the conditions of (b), and its vector part is nonzero by (a). Conversely, for every involution $(s,\tau)$ with $s\ne\zerov$ satisfying those conditions, (b) provides an element $g$ of order $2^k$ with $g^h=(s,\tau)$, and $\langle g\rangle$ is a codeword by (a), with involution $(s,\tau)$; one such codeword for each of these involutions gives a code. The optimum is therefore the number of involutions $(s,\tau)$ with $s\ne\zerov$ satisfying the conditions of (b).

To count them, fix an involution $\tau\in S_n$ with $mh$ transpositions, $m\ge 0$, the identity included. The vectors $s$ with $\tau(s)=s$ are those constant on each transposition of $\tau$, with arbitrary values on its $n-2mh$ fixed points, and the second condition of (b) asks their weight on the fixed points to be a multiple of $h$. This leaves $2^{mh}$ choices on the transpositions and $W_h(n-2mh)$ on the fixed points, from which we remove $s=\zerov$. Summing $2^{mh}W_h(n-2mh)-1$ over the $N(n,mh)$ involutions $\tau$ with $mh$ transpositions, and over $m\ge 0$, gives $J_k(n)$.
\end{proof}

Part~(b) can also be read off from the standard description of the conjugacy classes of $\Z_2\wr S_n$ by signed cycle types \cite[Chapter~4]{JamesKerber}, in which a cycle of $\sigma$ is negative when $x$ has odd weight on it, together with the rule for powers of such cycles \cite[Lemma~3.4]{AdinHegedusRoichman}: the $r$-th power of a cycle of length $\ell$ is a product of $\gcd(r,\ell)$ cycles of length $\ell/\gcd(r,\ell)$, negative exactly when the original cycle is negative and $r/\gcd(r,\ell)$ is odd. The enumeration of roots in full monomial groups, of which $\Z_2\wr S_n$ is one, goes back to Scharf \cite{Scharf}; see also \cite{AdinHegedusRoichman}, and \cite{KunduMondal} for powers in wreath products. We have kept the direct argument to make the proof self-contained.

\begin{corollary}\label{cor:unbounded}
For every fixed $k\ge 1$, $\APnd(n,2k,k)/\Aq(n,2k,k)\to\infty$ as $n\to\infty$, and this holds already for codes whose codewords are all cyclic.
\end{corollary}

\begin{proof}
By Theorem~\ref{thm:cyclic}(c), $\APnd(n,2k,k)\ge J_k(n)$, and $J_k(n)$ is attained by a code all of whose codewords are cyclic. On the other side, the members of a subspace code at distance $2k$ meet only in $\zerov$ and each contains $2^k-1$ nonzero vectors, so $\Aq(n,2k,k)\le(2^n-1)/(2^k-1)$. It therefore suffices to show that $J_k(n)$ grows faster than $2^n$.

Let $h=2^{k-1}$ as in Theorem~\ref{thm:cyclic}, let $n\ge 2h$, and put $j=h\lfloor n/2h\rfloor$. Then $j$ is a positive multiple of $h$ with $2j\le n$, so $J_k(n)$ has a term with $mh=j$, and $2j>n-2h$, so that $2j\ge n-2h+1$. Every term of $J_k(n)$ is nonnegative, and the one with $mh=j$ satisfies
\[
N(n,j)\bigl(2^{j}\,W_h(n-2j)-1\bigr)\;\ge\;N(n,j)\bigl(2^{j}-1\bigr)\;\ge\;N(n,j),
\]
since $W_h(f)\ge 1$, the zero vector being counted, and $j\ge 1$. Moreover $N(n,j)\ge(2j-1)!!$, because the fixed-point-free involutions of any $2j$ of the $n$ points, extended by the identity on the others, are $(2j-1)!!$ distinct involutions with $j$ transpositions; and $(2j-1)!!=\prod_{i=1}^{j}(2i-1)\ge\prod_{i=1}^{j}i=j!$. Finally $2^n\le 2^{2j+2h-1}=2^{2h-1}\,4^{j}$, so
\[
\frac{\APnd(n,2k,k)}{\Aq(n,2k,k)}\;\ge\;\frac{(2^k-1)\,J_k(n)}{2^n-1}\;\ge\;\frac{2^k-1}{2^{2h-1}}\cdot\frac{j!}{4^{j}}.
\]
As $n\to\infty$ with $k$ fixed, $j\to\infty$ and $j!/4^j\to\infty$, so the ratio tends to infinity, already for codes whose codewords are all cyclic.
\end{proof}

\begin{corollary}\label{cor:fixedk}
For every fixed $k\ge 1$, $J_k(n)/\iota(n)\to 4^{1-k}$ as $n\to\infty$. Hence
\[
\bigl(4^{1-k}-o(1)\bigr)\,\iota(n)\;\le\;\APnd(n,2k,k)\;\le\;\iota(n):
\]
for fixed $k$ the closed form of Proposition~\ref{prop:refined_packing} is sharp up to a constant factor, and codes with cyclic codewords already attain it up to that factor.
\end{corollary}

\begin{proof}
The upper bound is Proposition~\ref{prop:refined_packing}, and the lower one follows from Theorem~\ref{thm:cyclic} once we show that $J_k(n)/\iota(n)\to h^{-2}=4^{1-k}$, where $h=2^{k-1}$. For $k=1$ there is nothing to prove: then $h=1$, $W_1(f)=2^f$ and $J_1(n)=\iota(n)$. So let $k\ge 2$, whence $h\ge 2$. Throughout, $k$ is fixed, $n\to\infty$, and the constants implied by $O(\cdot)$ depend at most on $k$.

We first write both quantities in terms of
\[
a_j=N(n,j)\,2^{\,n-j}\quad(0\le j\le n/2),\qquad T=\sum_j a_j .
\]
By Proposition~\ref{prop:refined_packing}, $\iota(n)=\sum_jN(n,j)(2^{n-j}-1)=T-\sum_jN(n,j)$, and since $n-j\ge n/2$ we have $N(n,j)=2^{-(n-j)}a_j\le 2^{-n/2}a_j$; hence $\iota(n)=\bigl(1+O(2^{-n/2})\bigr)T$. Similarly, writing $\rho(f)=2^{-f}W_h(f)$, which satisfies $0\le\rho(f)\le 1$, the identity $2^{j}\,W_h(n-2j)=2^{n-j}\rho(n-2j)$ turns the definition of $J_k(n)$ into
\[
J_k(n)=\sum_{j\equiv 0\ (\mathrm{mod}\ h)}\bigl(a_j\,\rho(n-2j)-N(n,j)\bigr)=\sum_{j\equiv 0\ (\mathrm{mod}\ h)}a_j\,\rho(n-2j)+O\bigl(2^{-n/2}T\bigr),
\]
the sums running over $0\le j\le n/2$. Three estimates complete the proof.

First, $\rho(f)$ tends to $1/h$ exponentially fast. Since $h^{-1}\sum_{\omega^h=1}\omega^w$ equals $1$ when $h\mid w$ and $0$ otherwise,
\[
W_h(f)=\sum_{h\mid w}\binom{f}{w}=\frac1h\sum_{\omega^h=1}(1+\omega)^f,
\qquad\text{so}\qquad
\rho(f)=\frac1h+\frac1h\sum_{\substack{\omega^h=1\\ \omega\ne1}}\Bigl(\frac{1+\omega}{2}\Bigr)^{f}.
\]
For $\omega=e^{2\pi\mathrm{i}t/h}$ with $1\le t\le h-1$ we have $\lvert 1+\omega\rvert=2\lvert\cos(\pi t/h)\rvert\le 2\cos(\pi/h)$, and therefore $\lvert\rho(f)-1/h\rvert\le\cos(\pi/h)^f$, where $0\le\cos(\pi/h)<1$.

Second, the sequence $(a_j)$ is unimodal, with a small maximum and a small tail. With $f=n-2j$,
\[
\frac{a_{j+1}}{a_j}=\frac{N(n,j+1)}{2\,N(n,j)}=\frac{f(f-1)}{4(j+1)}=\frac{f(f-1)}{2(n-f)+4},
\]
which decreases as $j$ increases, since $f$ decreases and $n-f$ increases. Hence $(a_j)$ increases up to an index $j_0$ and decreases afterwards; the ratio crosses $1$ there, so $f_0=n-2j_0$ satisfies $f_0=\sqrt{2n}+O(1)$. For $j=j_0-u$ with $1\le u\le n^{1/4}$ we have $f=f_0+2u$, and since the ratio at $j_0$ is at most $1$,
\[
\begin{aligned}
\frac{a_{j_0-u+1}}{a_{j_0-u}}
&\le\frac{(f_0+2u)(f_0+2u-1)}{f_0(f_0-1)}\cdot\frac{2(n-f_0)+4}{2(n-f_0-2u)+4}\\
&\le\Bigl(1+\frac{2u}{f_0-1}\Bigr)^{2}\Bigl(1+\frac{2u}{n-f_0-2u}\Bigr)\le 1+\frac{Cu}{\sqrt n}
\end{aligned}
\]
for a constant $C$ and all large $n$, because $f_0\ge\sqrt n$ and $u\le n^{1/4}$. Consequently, for $1\le u\le n^{1/4}$,
\[
a_{j_0-u}=a_{j_0}\prod_{v=1}^{u}\Bigl(\frac{a_{j_0-v+1}}{a_{j_0-v}}\Bigr)^{-1}\ge a_{j_0}\prod_{v=1}^{u}\Bigl(1+\frac{Cv}{\sqrt n}\Bigr)^{-1}\ge a_{j_0}\,e^{-Cu^2/\sqrt n}\ge e^{-C}a_{j_0};
\]
summing over these $\lfloor n^{1/4}\rfloor$ indices gives $T\ge\lfloor n^{1/4}\rfloor\,e^{-C}a_{j_0}$, so $\max_ja_j=a_{j_0}=O(n^{-1/4}T)$. For the tail, let $F\ge 1$: wherever $f\le F+2$ the ratio is at most $(F+2)^2/\bigl(2(n-F-2)\bigr)$, which is $O(F^2/n)$ and at most $1/2$ for large $n$. The terms with $n-2j\le F$ therefore decrease geometrically from a first term of size $O(F^2/n)\,T$, and they sum to $O(F^2T/n)$.

Third, the residue classes modulo $h$ carry equal shares of $T$, up to $O(\max_j a_j)$. Extend the sequence $(a_j)$ by zero outside its original index range and write
\[
S_r=\sum_{j\equiv r\pmod h}a_j.
\]
By unimodality,
\[
\sum_{j\in\mathbb Z}|a_{j+1}-a_j|
=2\max_j a_j.
\]
Consequently,
\[
|S_{r+1}-S_r|
\leq \sum_{j\equiv r\pmod h}|a_{j+1}-a_j|
\leq 2\max_j a_j.
\]
Since $h$ is fixed, any two residue class sums differ by $O(\max_j a_j)$. As their sum is $T$, we obtain
\[
\sum_{j\equiv 0\pmod h}a_j
=\frac{T}{h}+O(\max_j a_j)
=\left(\frac1h+O(n^{-1/4})\right)T.
\]

Finally, take $F=\lfloor\log n\rfloor$ and split the sum for $J_k(n)$ according to whether $n-2j>F$. On the first part $\rho(n-2j)=1/h+O\bigl(\cos(\pi/h)^F\bigr)=1/h+o(1)$, and this part contains all of $\sum_{j\equiv0}a_j$ except $O(F^2T/n)=o(T)$; on the second part $0\le\rho\le 1$, so it contributes $O(F^2T/n)=o(T)$. Therefore
\[
J_k(n)=\Bigl(\frac1h+o(1)\Bigr)\Bigl(\frac1h+o(1)\Bigr)T+o(T)=\bigl(h^{-2}+o(1)\bigr)T=\bigl(4^{1-k}+o(1)\bigr)\,\iota(n).
\]
\end{proof}

At $k=2$ the formula gives $J_2(n)=16$, $60$, $346$, $1638$ and $8212$ for $n=4,\dots,8$, the values found by integer programming over the complete pools in Section~\ref{sec:operational}; the exact optima of Theorems~\ref{thm:main} and~\ref{thm:additional} are between $1.5$ and $2.2$ times larger. The convergence in Corollary~\ref{cor:fixedk} is fast at $k=2$, where $J_2(n)/\iota(n)$ lies between $0.20$ and $0.27$ for $4\le n\le 300$ and agrees with $1/4$ to three decimals for $30\le n\le 300$; it is slower for larger $k$. Along the parameters $(2k,2k,k)$ of Theorem~\ref{thm:main}, by contrast, cyclic codewords die out: $J_k(2k)=16$, $15$, $1$ and $0$ for $k=2,\dots,5$, the last because $U_{10}$ has no element of order $32$. A code at $(8,8,4)$ thus contains at most one cyclic codeword---the clique of Theorem~\ref{thm:main} has exactly one (Section~\ref{sec:struct_group})---and a code at $(10,10,5)$ none; along that sequence Question~\ref{q:asymp} remains open.

\section{Structural analysis of the constructions}\label{sec:structural}

The maximum-distance cliques exhibited in the proof of Theorem~\ref{thm:main} have substantial internal structure. This section analyzes them, with the exact cliques of Sections~\ref{sec:n4_complete} and~\ref{sec:additional} as a reference where they help, along four axes: the supports they use (Section~\ref{sec:support}), the group structure of their codewords and their classes under conjugation in $U_n$ (Section~\ref{sec:struct_group}), the rank and kernel of the binary supports (Section~\ref{sec:struct_rk}), and their relation to the linear codewords of a spread (Section~\ref{sec:no_linear}). Two phenomena stand out: the cliques contain no linear codeword at all, and the codewords they do contain fall into many inequivalent classes.

\subsection{Support structure of the cliques}\label{sec:support}

The cliques realizing the bounds in Theorem~\ref{thm:main} have the support structure recorded in Table~\ref{tab:support}; the invariants of those supports are analyzed in Section~\ref{sec:struct_rk}.

\begin{table}[h]
\centering
\caption{ Support structures of the cliques.}
\label{tab:support}
\small
\begin{tabular}{ccccc}
\toprule
$(n,d,k)$ & Total $M$ & Distinct supports & Subspace supports & Multi-structure supports \\
\midrule
$(4,4,2)$ & $24$ & $18$ & $15$ & $6$ supports with $2$ structures \\
$(6,6,3)$ & $253$ & $241$ & $123$ & $12$ supports with $2$ structures \\
$(8,8,4)$ & $1298$ & $1229$ & $343$ & $27$ supports with $\ge 2$ structures \\
$(10,10,5)$ & $3509$ & $3509$ & $774$ & $0$ \\
\bottomrule
\end{tabular}
\end{table}

Two structural mechanisms drive the gain over $\Aq(n,2k,k)$:

\emph{Multiple propelinear structures.} A single support, whether a subspace of $\F_2^n$ or not, may carry several propelinear structures, a possibility already studied for perfect codes in \cite{BMRS}. If two of them disagree in permutation on every nonzero support vector, the resulting codewords are disjoint in $U_n$ and can belong to the same clique. In the $(4,4,2)$ clique this mechanism appears in $6$ of the $18$ distinct supports; in $(6,6,3)$, in $12$ of $241$; in $(8,8,4)$, in $27$ of $1229$, and there it reaches an extreme, one support---not a subspace, of $\F_2$-rank $7$---carrying $11$ pairwise disjoint propelinear structures. 
It is absent in $(10,10,5)$, where all $3509$ supports are distinct. This may be a consequence of the sampling procedure rather than an intrinsic property of the parameter set.

The cases in which the candidates are enumerated completely support this reading. Along the whole sequence with $k=2$, from $n=4$ to $n=8$, the mechanism contributes between $23\%$ and $28\%$ of the clique---$6$, $30$, $154$, $851$ and $4136$ codewords out of $24$, $130$, $571$, $3024$ and $15060$---while the largest number of pairwise disjoint structures on a single support grows from $2$ to $26$. In the sampled cliques of Theorem~\ref{thm:main} it contributes at most $5.3\%$. 

The comparison crosses values of $k$, but the stability of the proportion across five lengths suggests that the mechanism may be more prevalent than the sampled cliques indicate. An exhaustive enumeration of the propelinear structures carried by a fixed support could provide further insight into this phenomenon.

Which supports carry several structures also varies. In the cliques with $k=2$ a subspace support always attains the record, and from $n=5$ onward only subspace supports do---up to $26$ structures on a single $2$-dimensional subspace of $\F_2^8$ at $(8,4,2)$, where the nonlinear supports reach at most $5$. At $(8,8,4)$, with codewords of order $16$, the pattern is the other way round: subspace supports carry at most $3$ structures and the largest multiplicities, up to $11$, occur on nonlinear supports of rank $7$. We do not attempt to explain the reversal; note that the comparison is between a clique drawn from a complete enumeration of the candidates and one drawn from a sampled pool.

\emph{Variety of supports.} The larger contribution comes from the supports themselves. The multi-structure mechanism accounts only for the codewords beyond the first on each support, $6$, $12$, $69$ and $0$ at the four parameter sets; the other $18$, $241$, $1229$ and $3509$ lie on pairwise distinct supports, far more than the $5$, $9$, $17$ and $33$ members of a spread. These include $k$-dimensional subspaces in much greater number than a spread can hold, and nonlinear codes of size $2^k$ containing $\zerov$. For $(10,10,5)$, all $3509$ codewords have distinct supports, of which $774$ are subspaces and $2735$ are nonlinear; the propelinear setting thus packs far more codewords than the $33$ permitted in the linear setting, and does so mostly on supports that are not subspaces at all---the reverse of $(4,4,2)$, where $20$ of the $24$ codewords lie on subspaces. For $(8,8,4)$, $343$ of the $1229$ distinct supports are subspaces and $886$ are nonlinear. Note that a subspace support does not make a codeword linear: in both of these cliques the number of subspace supports is in the hundreds while the number of linear codewords is zero. The proportion of distinct supports that are not subspaces increases across the four parameter
sets: 17\%, 49\%, 72\% and 78\%, respectively.

\subsection{Group structure and conjugacy classes of the codewords}\label{sec:struct_group}

Abstractly, each codeword $C_i^*$ is a group of order $2^k$; there are $2$, $5$, $14$ and $51$ such groups for $k=2,3,4,5$. For $k\le 3$ we determined the isomorphism class of every codeword from its multiset of element orders, which suffices because the groups of order $4$ and those of order $8$ have pairwise distinct order profiles.

At $(4,4,2)$ the $24$ codewords split into $15$ of type $V_4=\Z_2^2$ and $9$ of type $\Z_4$. Of the $6$ pairs of codewords sharing a support, $2$ consist of codewords of different types (pairs $(1,2)$ and $(20,21)$ of Table~\ref{tab:clique24}), so a single support can carry non-isomorphic structures. At $(6,6,3)$ the types distribute as
\begin{center}
\begin{tabular}{lcccc}
\toprule
$D_4$ & $\Z_4\times\Z_2$ & $\Z_8$ & $Q_8$ & $\Z_2^3$ \\
\midrule
$169$ & $53$ & $6$ & $9$ & $16$ \\
\bottomrule
\end{tabular}
\end{center}

All five groups of order $8$ occur, the dihedral group $D_4$ alone accounting for $67\%$ of the clique. In order $8$ the type determines the minimal number of generators, so the clique has $6$, $231$ and $16$ codewords with $\grank=1$, $2$ and $3$. The $16$ codewords of type $\Z_2^3$ are elementary abelian without being linear: each carries a nontrivial permutation on some nonzero support vector, and the clique contains no linear codeword (Section~\ref{sec:no_linear}), although $123$ of its $241$ supports are subspaces---a subspace support constrains the vector part alone.

For orders $16$ and $32$, with $14$ and $51$ isomorphism types, we record instead two invariants preserved by conjugation, the minimal number of generators and the exponent, in Tables~\ref{tab:cross884} and~\ref{tab:cross10105}.

\begin{table}[h]
\centering
\caption{ Distribution of codewords by minimal number of generators and exponent for $(8,8,4)$.}
\label{tab:cross884}
\begin{tabular}{lrrrrr}
\toprule
$\grank(C^*)$ & $\exp=2$ & $\exp=4$ & $\exp=8$ & $\exp=16$ & Total \\
\midrule
$1$ & $0$ & $0$ & $0$ & $1$ & $1$ \\
$2$ & $0$ & $252$ & $668$ & $0$ & $920$ \\
$3$ & $0$ & $270$ & $0$ & $0$ & $270$ \\
$4$ & $107$ & $0$ & $0$ & $0$ & $107$ \\
\midrule
Total & $107$ & $522$ & $668$ & $1$ & $1298$ \\
\bottomrule
\end{tabular}
\end{table}

\begin{table}[h]
\centering
\caption{ Distribution of codewords by minimal number of generators and exponent for $(10,10,5)$.}
\label{tab:cross10105}
\begin{tabular}{lrrrrr}
\toprule
$\grank(C^*)$ & $\exp=2$ & $\exp=4$ & $\exp=8$ & $\exp=16$ & Total \\
\midrule
$2$ & $0$ & $1457$ & $1048$ & $18$ & $2523$ \\
$3$ & $0$ & $297$ & $36$ & $0$ & $333$ \\
$4$ & $0$ & $4$ & $0$ & $0$ & $4$ \\
$5$ & $649$ & $0$ & $0$ & $0$ & $649$ \\
\midrule
Total & $649$ & $1758$ & $1084$ & $18$ & $3509$ \\
\bottomrule
\end{tabular}
\end{table}

Nonabelian codewords dominate both cliques: $1171$ of $1298$ ($90\%$) at $(8,8,4)$ and $2860$ of $3509$ ($82\%$) at $(10,10,5)$. At $(8,8,4)$ one codeword is cyclic, $107$ are elementary abelian, and $920$, some $71\%$ of the clique, need two generators---among them the codeword of Example~\ref{ex:nonlinear_support}, of exponent $8$. At $(10,10,5)$ none is cyclic, only four have $\grank(C^*)=4$, and the $649$ elementary abelian codewords are all the abelian ones. At $(8,8,4)$, Table~\ref{tab:cross884} is almost diagonal, the two invariants determining each other except at $\grank(C^*)=2$, which splits between exponents $4$ and $8$; at $(10,10,5)$ two rows split, and the largest cell holds only $42\%$ of the clique. That $\grank(C^*)=k$ goes with exponent $2$ is a theorem rather than a finding: a group of order $2^k$ needs $k$ generators exactly when it is elementary abelian. As at $(6,6,3)$, none of the elementary abelian codewords is linear. The cliques are thus dominated by nonabelian groups, absent from the subspace setting, and use the elementary abelian type in a form the linear setting cannot produce.

\paragraph{Classes under conjugation.}\label{sec:struct_conj}  

A natural equivalence relation on the set of nondegenerate codewords is induced by conjugacy in the ambient group: $C_1^*\sim C_2^*$ if $gC_1^*g^{-1}=C_2^*$ for some $g\in U_n$.

On linear codewords it acts through $S_n$ alone, since $(y,\sigma)(v,\id)(y,\sigma)^{-1}=(\sigma(v),\id)$, so on subspace codes it is permutation equivalence, finer than the equivalence under $GL_n(\F_2)$ usually considered for them.

Conjugation preserves the isomorphism type, so its classes refine the isomorphism types above, and they do so considerably. Exhaustive conjugation by all $384$ elements of $U_4$ splits the $24$ codewords of $(4,4,2)$ into $12$ classes, of sizes $\{5,4,3,2,2,2,1,1,1,1,1,1\}$, against $2$ isomorphism types; by all $46\,080$ elements of $U_6$, the $253$ codewords of $(6,6,3)$ into $46$ classes, the largest of $41$ codewords, with $17$ singletons, against $5$ types. Codewords of one abstract group thus sit in $U_n$ in many inequivalent ways. Conjugacy also cuts across the division of supports into subspaces and nonlinear codes: at $(4,4,2)$ the class of size $5$ contains every codeword with nonlinear support---entries $7$, $8$, $16$ and $24$ of Table~\ref{tab:clique24}---together with entry $17$, whose support is a subspace. This is possible because conjugation by a translation $(y,\id)$ sends $(x,\sigma)$ to $(x+y+\sigma(y),\sigma)$, a shift that depends on the permutation attached to each support vector.

For the larger parameters exhaustive conjugation is out of reach, $\lvert U_8\rvert\approx 10^{7}$ and $\lvert U_{10}\rvert\approx 3.7\times 10^{9}$, and randomized search over so small a fraction of the group would measure the sampling rather than the geometry. The $5$ and $7$ distinct combinations of minimal number of generators and exponent in Tables~\ref{tab:cross884} and~\ref{tab:cross10105} still give at least $5$ and $7$ classes. In a spread, by contrast, all members are of a single isomorphism type and, under $GL_n(\F_2)$, the equivalence usually considered for subspaces, they form a single class: the optimal subspace code is structurally uniform, while the propelinear cliques vary both in the groups they use and, far more, in how those groups are embedded in $U_n$.

\subsection{Rank and kernel of the binary supports}\label{sec:struct_rk}

For each codeword $C^*$ with support $C=\supp(C^*)\subseteq\F_2^n$ we compute the two classical invariants of a binary nonlinear code: the $\F_2$-rank $\rank(C)=\dim\langle C\rangle$ and the dimension of the kernel $K(C)=\{x\in\F_2^n:C+x=C\}$ \cite{BGH}, which have been used to distinguish nonequivalent nonlinear codes, notably perfect codes \cite{EtzionVardyPerfect,PhelpsVillanueva}. For a $k$-dimensional subspace both equal $k$.
Table~\ref{tab:rk_dim} counts codewords, not distinct supports as Table~\ref{tab:support} does, so the two differ wherever a support carries several structures.

\begin{table}[H]
\centering
\caption{ Distribution of ranks and kernel dimensions of the codeword supports.}
\label{tab:rk_dim}
\begin{tabular}{lll}
\toprule
Case & Subspace support & Nonlinear support \\
\midrule
$(4,4,2)$, $M=24$ & $(2,2)\times 20$ & $(3,0)\times 4$ \\
$(6,6,3)$, $M=253$ & $(3,3)\times 135$ & $(4,1)\times 93$, $(5,0)\times 25$ \\
$(8,8,4)$, $M=1298$ & $(4,4)\times 364$ & $(5,2)\times 353$, $(6,1)\times 42$, $(6,0)\times 224$,\\
 & & $(7,1)\times 97$, $(7,0)\times 217$, $(8,1)\times 1$ \\
$(10,10,5)$, $M=3509$ & $(5,5)\times 774$ & $(6,3)\times 452$, $(6,1)\times 62$, $(6,0)\times 93$,\\
 & & $(7,2)\times 236$, $(7,1)\times 288$, $(7,0)\times 368$,\\
 & & $(8,2)\times 205$, $(8,1)\times 80$, $(8,0)\times 512$,\\
 & & $(9,2)\times 161$, $(9,1)\times 59$, $(9,0)\times 217$,\\
 & & $(10,1)\times 2$ \\
\bottomrule
\end{tabular}
\end{table}

The subspace supports contribute the single pair $(k,k)$, so all the variety lies on the nonlinear side, where the number of distinct pairs runs $1$, $2$, $6$, $13$ across the four cliques---partly, because the larger cliques contain more codewords. Supports of trivial kernel occur in every case, necessarily at $(4,4,2)$ by Proposition~\ref{prop:kernel_dichotomy} below, and from $(6,6,3)$ onward alongside intermediate kernels, so the supports are not confined to unions of cosets of a nontrivial subspace. The rank reaches the ambient dimension $n$ at $(8,8,4)$ and $(10,10,5)$: those supports span $\F_2^n$ while occupying only $2^k$ of its $2^n$ vectors.

\begin{proposition}[Forced dichotomy of $\dim K$ for $|C|=4$]\label{prop:kernel_dichotomy}
Let $C\subseteq\F_2^n$ be a subset of cardinality $4$. Then $\dim K(C)\in\{0,2\}$: the case $\dim K(C)=1$ is impossible. If moreover $\zerov\in C$, as for every support of a codeword, then $\dim K(C)=2$ exactly when $C$ is a subspace.
\end{proposition}

\begin{proof}
The kernel $K(C)$ is a subspace of $\F_2^n$, and $c+K(C)\subseteq C$ for every $c\in C$; hence $C$ is a union of cosets of $K(C)$, so $\lvert K(C)\rvert$ divides $\lvert C\rvert=4$ and $\dim K(C)\le 2$.

Suppose that $\dim K(C)=1$, say $K(C)=\{\zerov,w\}$. Then $C$ is the union of two distinct cosets, $C=\{a,\,a+w,\,b,\,b+w\}$ for some $a,b\in C$, and $a+b\notin\{\zerov,w\}$ because the cosets are distinct. The subspace $D=\langle w,\,a+b\rangle$ therefore has dimension $2$, and $C=a+D$ is an affine plane. But $a+D+x=a+D$ holds exactly when $x\in D$, so $K(C)=D$ has dimension $2$, a contradiction. Hence $\dim K(C)\in\{0,2\}$.

If $\dim K(C)=2$, then $\lvert K(C)\rvert=4=\lvert C\rvert$, so $C$ is a single coset $c+K(C)$; when $\zerov\in C$ this coset is $K(C)$ itself, a subspace. Conversely, if $C$ is a subspace of dimension $2$, then $C+x=C$ exactly when $x\in C$, so $K(C)=C$ and $\dim K(C)=2$.
\end{proof}

For $\lvert C\rvert=2^k$ with $k\ge 3$ intermediate kernel dimensions are admissible, and they arise in the larger cliques.

\begin{example}[A nonlinear support closing as a group]\label{ex:nonlinear_support}
To illustrate how a nonlinear subset of $\F_2^8$ of size $16$ carries a nondegenerate propelinear structure, consider the following codeword from the $(8,8,4)$ clique, of rank $5$ and kernel dimension $2$. Writing each element as $(x,\sigma)$ with $x\in\F_2^8$ a bit-string and $\sigma\in S_8$ in cycle notation, the subgroup is generated by
\[
g_1=(00101110,\,(1\,6\,2\,4\,7\,8\,3\,5)),\qquad g_2=(00011000,\,(1\,2)(3\,7)(6\,8)),
\]
of orders $8$ and $2$ respectively---a minimal generating set, so that $\grank(C^*)=2$ for this codeword, the value taken by $920$ of the $1298$ codewords of the clique (Table~\ref{tab:cross884})---and consists of $16$ elements closed under the product of $U_n$. As a group it is the semidihedral group of order $16$,
\[
SD_{16}=\langle a,b \mid a^8=b^2=1,\; bab^{-1}=a^3\rangle,
\]
the presentation being realized by $a=g_1$ and $b=g_2$: one checks directly that $g_1^8=g_2^2=\e$ and $g_2g_1g_2^{-1}=g_1^3$. It is nonabelian, of maximal class, with center of order $2$; its order profile is $1+5+6+4$ elements of orders $1,2,4,8$ respectively. Its support is the nonlinear code
\[
C=\{00000000,\,00000101,\,00011000,\,00011101,
\]
\[
00101110,\,00110011,\,01001110,\,01010011,
\]
\[
10101100,\,10110001,\,11001100,\,11010001,
\]
\[
11100010,\,11100111,\,11111010,\,11111111\}.
\]
The support is not a subspace: for instance $00000101+00101110=00101011$ does not belong to it, and $48$ of the $120$ pairs of distinct support vectors fail to close in the same way. Its kernel, of dimension $2$ as recorded in Table~\ref{tab:rk_dim}, is
\[
K=\{00000000,\,00011101,\,11100010,\,11111111\},
\]
a $2$-dimensional subspace of $\F_2^8$ contained in the support. 

Thus the support is a nonlinear binary code of size $16$ and rank $5$, while the associated propelinear codeword is a subgroup of $U_8$ of order $16$.
\end{example}

The kernel also controls spread-compatibility: if $(x,\id)\in C^*$, then $(x,\id)(y,\sigma)=(x+y,\sigma)\in C^*$ for every $(y,\sigma)\in C^*$, so $x\in K(\supp(C^*))$. A codeword whose support has trivial kernel therefore contains no translation other than $\e$, that is, it is spread-compatible in the sense of Section~\ref{sec:product}; by Proposition~\ref{prop:kernel_dichotomy}, this holds for every codeword of order $4$ with nonlinear support.

\subsection{ The role of linear codewords}\label{sec:no_linear}

None of the codewords in the cliques of Theorem~\ref{thm:main} is linear, although a spread of $\F_2^n$ embeds as $s=(2^n-1)/(2^k-1)$ pairwise disjoint linear codewords $\widetilde V_i=\{(v,\id):v\in V_i\}$, which one might expect optimal cliques to use as a free starting point.

\paragraph{Exact cases.} At $n=4$ the enumeration is exhaustive, so the pool contains every linear codeword---$35$, $15$ and one of orders $4$, $8$ and $16$---and at every distance $2<d\le 2k$ no optimal clique contains one. Forcing a linear codeword into the ILP lowers the optimum strictly in each of these cases:
\begin{center}
\begin{tabular}{lcccccc}
\toprule
$(n,d,k)$ & $(4,4,2)$ & $(4,4,3)$ & $(4,4,4)$ & $(4,6,3)$ & $(4,6,4)$ & $(4,8,4)$ \\
\midrule
Optimum & $24$ & $46$ & $17$ & $8$ & $5$ & $2$ \\
With a linear codeword & $22$ & $44$ & $12$ & $6$ & $3$ & $1$ \\
\bottomrule
\end{tabular}
\end{center}
At $d\le 2$ the distance condition is vacuous, and linear codewords belong to the optimum like all others. For larger parameters this strong form fails, already at $(5,4,2)$. There and at $(6,4,2)$ the candidates are enumerated completely and the optima, $130$ and $571$, are certified, and the ILP attains them both when it is required to include a linear codeword and when linear codewords are forbidden: some optimal cliques contain a linear codeword and others none.  In every case where $2<d\leq 2k$ for which
the optimum is known, there exists an optimal clique containing no linear codewords.

\paragraph{The cliques we report.} All the cliques recorded in Theorems~\ref{thm:main} and~\ref{thm:additional} are entirely nonlinear. At $(9,6,3)$ the initial greedy clique of $16364$ codewords included six linear ones, and every clique obtained from it by ILP, from $16408$ up to $20036$, contains none. At $(8,8,4)$ and $(10,10,5)$ the pool held only a sample of the linear codewords (Section~\ref{sec:search}), but whether one could be added can be checked against the cliques directly. A linear codeword consists of translations $(v,\id)$ only, so it can be added to a clique exactly when none of its nonzero vectors appears as a translation in a codeword of the clique. The cliques leave very few translations free: their codewords contain $58$ of the $63$ nonzero translations of $U_6$, $254$ of the $255$ of $U_8$ and $978$ of the $1023$ of $U_{10}$. At $(6,6,3)$ and $(8,8,4)$ the free ones are fewer than the $2^k-1$ a linear codeword needs, and at $(10,10,5)$ a direct search shows that no $5$-dimensional subspace lies inside the $45$ free ones. No linear codeword can therefore be added to any of the three cliques: linear codewords are not so much rejected by the search as crowded out. This is a statement about these cliques; that no optimal clique contains a linear codeword is certified only for $n=4$.

\paragraph{The structural reason.} Proposition~\ref{prop:spread_compat} shows why a spread is a poor starting point: a codeword with $\pi_v=\id$ at some nonzero support vector meets a member of every spread. Its effect can be measured exactly at $(4,4,2)$. Of the $252$ nondegenerate subgroups of order $4$ in $U_4$, only $40$ are spread-compatible, and at most $9$ of these are pairwise disjoint (ILP, gap zero), so the largest clique containing a spread has $5+9=14$ codewords against the optimum of $24$: retaining the spread costs $42\%$ of the code.  In the maximum-distance cliques of Theorem~\ref{thm:main}, the improvement is thus achieved by replacing linear codewords rather than augmenting a spread.

\paragraph{Spread geometry in the supports.} The cliques also make limited use of the geometry of spreads. Their supports include $15$, $123$, $343$ and $774$ subspaces at the four parameter sets of Theorem~\ref{thm:main}, but at most $5$, $7$, $7$ and $8$ of these are pairwise disjoint (ILP, gap zero), against $5$, $9$, $17$ and $33$ members of a spread: a complete spread at $(4,4,2)$, less than a quarter of one at $(10,10,5)$. What matters seems to be the order of the codewords: at $(8,4,2)$, where the candidates are enumerated completely, the subspace supports contain a full spread of $85$ lines, whereas at $(8,8,4)$, at the same length, they contain $7$ of $17$. Outside the exact cases, however, this fraction may reflect the sampling as much as the optimum.

\section{On a possible operational interpretation}\label{sec:operational}

The results of this paper concern an extremal problem in algebraic combinatorics and do not depend on any communication model, as discussed in the introduction. This section collects exploratory remarks on whether the combinatorial advantage might translate into an operational one in network coding; we do not resolve the question.

The classical subspace codes of \cite{KK} are motivated by noncoherent random linear network coding: a transmitter injects a basis of a subspace $V$, and a receiver collects random linear combinations of these vectors, possibly corrupted, which span a subspace close to $V$. Decoding amounts to recovering $V$ in the metric $\dS$. A natural concern is whether the strict improvement reported in Theorem~\ref{thm:main} survives a rate-equivalent comparison. Transmitting an element $(v,\pi_v)\in U_n$ requires more information than transmitting a single vector $v\in\F_2^n$, and one might argue that the appropriate comparison is between propelinear codes of length $n$ and subspace codes in some higher-dimensional space.

The cost of specifying a propelinear codeword depends on its minimal number of generators $\grank(C^*)$, defined in Section~\ref{sec:verification}: a property of $C^*$ as an abstract group, unrelated in general to the $\F_2$-rank of its support used in Section~\ref{sec:struct_rk}. A $k$-dimensional subspace of $\F_2^n$ is the elementary abelian group $\Z_2^k$ and needs $k$ basis vectors, and subspace codes are confined to this case. Propelinear codewords can be any nondegenerate subgroups of $U_n$ of order $2^k$, and their minimal number of generators can be smaller: $\grank=2$ for groups such as $D_4$, $Q_8$ and $\Z_4\times\Z_2$, and $\grank=1$ for cyclic groups. Specifying a generator $(v,\pi_v)\in U_n$ takes $n+\lceil\log_2 n!\rceil$ bits, $n$ for the vector and $\lceil\log_2 n!\rceil$ for the permutation, so a codeword given by $\grank$ generators costs $\grank\,(n+\lceil\log_2 n!\rceil)$ bits, against $kn$ bits for a basis of a $k$-dimensional subspace.

What makes this more than a hypothetical is that the computed cliques are dominated by codewords with few generators. The full generator-count distributions are recorded in Section~\ref{sec:struct_group}: the extreme value $\grank=k$ does occur---the $107$ elementary abelian codewords of the $(8,8,4)$ clique and the $649$ of $(10,10,5)$ need $4$ and $5$ generators respectively---but the majority of each clique sits at $\grank\le 2$. Restricting each clique to its codewords with $\grank\le 2$ yields subcodes of $24$, $237$, $921$ and $2523$ codewords at the four parameter sets of Theorem~\ref{thm:main}, still factors of $4.80\times$, $26.3\times$, $54.2\times$ and $76.5\times$ over the subspace optima. These factors are themselves increasing, so the restriction to two-generated codewords costs cardinality without disturbing the trend. Table~\ref{tab:opcost} lists the sizes $M_{\le 2}$ of these subcodes. The propelinear specification cost is given for $\mu=2$, while $M_{\leq 2}$ denotes the cardinality of the constructed subcode with at most two generators per codeword, where available.

\begin{table}[H]
\centering
\caption{ Comparison of per-codeword specification costs.}
\label{tab:opcost}
\begin{tabular}{cccccc}
\toprule
$(n,d,k)$ & $\grank$ & subspace cost  & propelinear cost  & cheaper & $M_{\le 2}$ vs $\Aq$ \\
& & $kn$ & $\grank\cdot(n+\lceil\log_2 n!\rceil)$ & & \\
\midrule
$(4,4,2)$ & $2$ & $8$  & $18$ & subspace & $24$ vs $5$ \\
$(6,6,3)$ & $2$ & $18$ & $32$ & subspace & $237$ vs $9$ \\
$(8,8,4)$ & $2$ & $32$ & $48$ & subspace & $921$ vs $17$ \\
$(10,10,5)$ & $2$ & $50$ & $64$ & subspace & $2523$ vs $33$ \\
$(16,16,8)$ & $2$ & $128$ & $122$ & \textbf{propelinear} & open$^{*}$ vs $257$ \\
\bottomrule
\end{tabular}

\smallskip
{\footnotesize $^{*}$Codewords with $\grank=2$ do exist at $(16,16,8)$: with $\beta$ the block map in the proof of Proposition~\ref{prop:prodspread} and $C^*=\langle(10000000,(1\,2\,\cdots\,8))\rangle$, a nondegenerate cyclic subgroup of $U_8$ of order $16$, the subgroup $\beta(C^*\times C^*)\cong\Z_{16}\times\Z_{16}$ of $U_{16}$ is nondegenerate, of order $256$, and needs two generators. What remains open is the cardinality: Corollary~\ref{cor:n16} gives $\APnd(16,16,8)\ge 1251$, but none of the codewords of that family is two-generated, by Remark~\ref{rem:grank_lift}.}
\end{table}

At the parameters of this paper the subspace codeword is still the cheaper one to specify, and we do not claim otherwise; indeed the concern above, if anything, understates the cost of the permutation component, since $\log_2 n!>n$ for $n\ge 4$. The point is the growth rate. With $\grank$ capped at $2$---on the subcodes just described, at the cost of part of the cardinality---the propelinear specification cost $2(n+\lceil\log_2 n!\rceil)$ grows only as $\Theta(n\log n)$, while the subspace cost $kn=n^2/2$ grows quadratically. The two curves cross at $(n,k)=(16,8)$: there a propelinear codeword costs $2(16+45)=122$ bits against $kn=128$ for a subspace basis, and the gap widens for all larger parameters. 

For codewords with $\mu\leq 2$, the disadvantage in specification cost therefore disappears as $n$ increases\ along the parameters $(2k,2k,k)$. At the computed parameters, the restriction to at most two generators still preserves a substantial cardinality advantage over subspace codes.

It is a suggestive coincidence that the crossover occurs exactly at the length $n=16$ where the classical nonlinear codes first appear (Problem~\ref{prob:classical} in Section~\ref{sec:conjectures}): the regime in which propelinear codewords become cheaper to specify than subspace codewords is also the first regime in which they can draw on the classical nonlinear families. By Corollary~\ref{cor:n16}, that regime is already populated in cardinality: $\APnd(16,16,8)\ge 1251$ against $\Aq(16,16,8)=257$. The lifted family does not, however, realize the crossover itself, since the lift doubles $\grank$ (Remark~\ref{rem:grank_lift}): it consists of linear codewords and codewords with $\grank\ge 4$, costing at least $244$ bits each, against the $122$ of a two-generated codeword. Exhibiting a large disjoint family of \emph{two-generated} codewords at $(16,16,8)$---the object that would combine the cost advantage with the cardinality advantage---is an instance of Problem~\ref{prob:rank_constrained} below.

The restriction can be pushed to its extreme, $\grank=1$, and at maximum distance Theorem~\ref{thm:cyclic} settles it exactly: the largest code with cyclic codewords has $J_k(n)$ codewords. At $(n,4,2)$ with $4\le n\le 8$ these are $16$, $60$, $346$, $1638$ and $8212$, values that the integer program over the exhaustive pools confirms with gap zero. Codes whose codewords are all cyclic, each specified by a single generator, thus exceed the subspace optima $\Aq=5$, $9$, $21$, $41$ and $85$ by factors of $3.20$, $6.67$, $16.48$, $39.95$ and $96.61$, and reach between $46\%$ and $67\%$ of the unrestricted optima. For every fixed $k$ the restriction costs at most a constant factor as $n$ grows (Corollary~\ref{cor:fixedk}); along the parameters $(2k,2k,k)$, on the other hand, it leaves nothing from $k=5$ on, since no element of $U_{2k}$ then has order $2^k$.

\begin{problem}\label{prob:rank_constrained}
Determine the maximum cardinality $\APnd(n,d,k;\grank_0)$ of a propelinear subgroup code whose codewords need at most $\grank_0$ generators. For $\grank_0=1$ and $d=2k$ the value is $J_k(n)$ by Theorem~\ref{thm:cyclic}; what is it for $d<2k$? For $\grank_0=2$, does $\APnd(16,16,8;2)$ exceed $\Aq(16,16,8)=257$, so that the cost advantage of Table~\ref{tab:opcost} comes with a cardinality advantage? And does $\APnd(2k,2k,k;2)/\Aq(2k,2k,k)$ grow without bound?
\end{problem}

Cost is not the only issue, and the main obstruction to an operational interpretation is structural. In the operator channel of \cite{KK}, the codewords are subspaces precisely because subspaces are invariant under the random $\F_q$-linear combinations performed by intermediate network nodes: if a relay forms $z=\alpha x+\gamma y$ from two received vectors, belonging to the transmitted subspace, then $z$ also belongs to that subspace. The propelinear structure does not enjoy this invariance. The support of a codeword is closed under the twisted operation $x*y=x+\pi_x(y)$ of \eqref{eq:propop}, not under coordinate-wise addition: for $x,y$ in the support, $x+y$ need not lie in it, so a random linear mixing of the transmitted vectors does not in general return vectors of the transmitted codeword. Even on a subspace support, which is closed under addition, the received vectors determine at most the support, and a single support may carry several codewords (Section~\ref{sec:support}). Consequently, the codes of Theorem~\ref{thm:main} are not drop-in replacements for subspace codes in a noncoherent random linear network coding channel; they are better understood as a strict improvement on the underlying \emph{combinatorial packing problem} in the metric $\dP$, which coincides with the subspace packing problem on linear codewords. Whether a channel model exists in which this combinatorial advantage becomes an operational one is the content of the following problem.

\begin{problem}\label{prob:opcoding}
Identify a network-coding-type channel model on a propelinear ambient (e.g., transmissions in $U_n$ rather than in $\F_2^n$, or transmissions of vectors with a side channel for permutation identifiers) under which the propelinear subgroup codes of Theorem~\ref{thm:main} provide an unambiguous error-correction advantage over subspace codes, and characterize the corresponding decoding algorithm.
\end{problem}

The strict combinatorial improvement of Theorem~\ref{thm:main} suggests these questions are worth pursuing: if an operational setting can be identified in which the permutation component of propelinear codewords does not need to be transmitted explicitly (for instance, when it represents routing or scheduling metadata that the channel already carries), the metric extension we develop here could translate into a coding advantage, provided the channel also respects the propelinear structure in the sense discussed above.

\section{Conjectures and open problems}\label{sec:conjectures}

Some problems are stated where they arise: Problem~\ref{prob:tighten} on the upper bounds (Section~\ref{sec:bounds}), Conjecture~\ref{conj:submax} on the sub-maximum regime (Section~\ref{sec:additional}), and Problems~\ref{prob:rank_constrained} and~\ref{prob:opcoding} on the operational side (Section~\ref{sec:operational}). This section collects the others.

\subsection{Asymptotic behavior}

For every fixed $k$ the order of growth of $\APnd(n,2k,k)$ is known up to a constant factor (Corollary~\ref{cor:fixedk}), so the ratio $\APnd(n,2k,k)/\Aq(n,2k,k)$ is unbounded as $n\to\infty$ (Corollary~\ref{cor:unbounded}), and the exact values with $k=2$ show how early the growth sets in: $4.80$, $14.44$, $27.19$, $73.76$ and $177.18$ at $n=4,\dots,8$. Both results rest on cyclic codewords, which die out along the parameters $(2k,2k,k)$ of Theorem~\ref{thm:main}, where $k$ grows with $n$ (Section~\ref{sec:cyclic}). There the factors grow as well,
\[
\frac{\APnd(4,4,2)}{\Aq(4,4,2)}= 4.80,\quad
\frac{\APnd(6,6,3)}{\Aq(6,6,3)}\ge 28.11,\quad
\frac{\APnd(8,8,4)}{\Aq(8,8,4)}\ge 76.35,\quad
\frac{\APnd(10,10,5)}{\Aq(10,10,5)}\ge 106.33,
\]

but only the first ratio is exact; the remaining
three are lower bounds, obtained from sampled candidate pools; at $(6,6,3)$ the complete list of candidates is known, and it gives the upper bound $272$ (Section~\ref{sec:verification}). The increasing lower bounds motivate the following question.

\begin{question}\label{q:asymp}
Is the ratio $\APnd(2k,2k,k)/\Aq(2k,2k,k)$ unbounded as $k\to\infty$? More generally, along which sequences of parameters in which $k$ grows with $n$ does the ratio $\APnd(n,2k,k)/\allowbreak\Aq(n,2k,k)$ grow without bound?
\end{question}

The counting bound points to a positive answer. By Proposition~\ref{prop:refined_packing}, $\APnd(n,2k,k)\le\iota(n)$, the number of involutions of $U_n$ with nonzero vector part, which is of order $2^{n/2}\sqrt{n!}$ up to a factor $e^{O(\sqrt n)}$, against $\Aq(n,2k,k)\le(2^n-1)/(2^k-1)$: whatever the relation between $k$ and $n$, the room available to propelinear codewords exceeds that available to subspace codewords by a factor that grows faster than any exponential in $n$. This does not settle the question: for fixed $k$ the bound is attained up to a constant factor (Corollary~\ref{cor:fixedk}), but along $(2k,2k,k)$ our constructions are far from it (Table~\ref{tab:packing}).  The counting bound, however, does not rule out an unbounded improvement factor along this sequence. 
One route to a positive answer runs through the multi-structure mechanism of Section~\ref{sec:support}: codewords supported on distinct members of a spread are automatically disjoint, so it would suffice that every member of a spread of $\F_2^{2k}$ carry a number of pairwise disjoint propelinear structures growing without bound with $k$. Problem~\ref{prob:tighten} asks for an upper bound on the same quantity.

\paragraph{Counting questions underlying the gain.} A precise account of the gain at given parameters would have to answer three questions. Among the $\binom{n}{k}_2$ subspaces of $\F_2^n$, how many admit nontrivial propelinear structures? Among the nonlinear codes of size $2^k$ containing $\zerov$, how many admit a propelinear structure at all? And how do these counts combine when packing into a clique? We leave these questions open.

\subsection{Exact values and the sub-maximum regime}

The bounds in Theorem~\ref{thm:main} for $(6,6,3)$, $(8,8,4)$ and $(10,10,5)$ are obtained by ILP over sampled candidate pools; at $(6,6,3)$ the complete list of candidates is known, but an ILP over it did not close the gap (Section~\ref{sec:verification}). The true values of $\APnd$ may be substantially larger than the reported lower bounds. Together with the upper bounds of Table~\ref{tab:packing}, the three values are currently located in the intervals
\[
253\le\APnd(6,6,3)\le 272,\qquad
1298\le\APnd(8,8,4)\le 15060,\qquad
3509\le\APnd(10,10,5)\le 911\,688 .
\]

\begin{problem}\label{prob:exact}
Determine $\APnd(6,6,3)$, $\APnd(8,8,4)$ and $\APnd(10,10,5)$ exactly.
\end{problem}

For $(4,4,2)$ this was achieved by integer linear programming over the complete candidate pool of $252$ subgroups (Theorem~\ref{thm:main}), and for the cases with $k=2$ of Theorem~\ref{thm:additional} by matching a clique with the linear relaxation over the complete pool. At $(6,6,3)$ the candidates have been enumerated completely (Section~\ref{sec:verification}), but neither the certified relaxation, whose value $272.89$ is not an integer, nor an ILP over the complete list run for four hours closes the gap. At $(8,8,4)$ and $(10,10,5)$ the candidate pool is generated by sampling and is incomplete, and exact determination would require a complete enumeration, out of reach at these lengths, or theoretical arguments.

The second family of open cases lies below maximum distance. Theorem~\ref{thm:main} addresses the regime $d=2k$, with $n=2k$, where the subspace optimum is attained by spreads, but strict gains are also exhibited for $d<2k$: with exact values at $n=4$, where every entry of Theorem~\ref{thm:n4_complete} with $d<2k$ and $k\ge 2$ is strict, and at $(6,4,3)$, with a factor above $63$; Conjecture~\ref{conj:submax} asserts that they persist in general. What remains unclear is the mechanism. For $d<2k$ propelinear codewords may share nonidentity elements, and the relation between their intersection and that of their supports is subtle: a common element forces a common support vector, so $\lvert C_1^*\cap C_2^*\rvert\le\lvert\supp(C_1^*)\cap\supp(C_2^*)\rvert$, but two codewords may share a support vector while carrying different permutations on it, and the inequality can be strict: the two codewords of Example~\ref{ex:two_structures} have the same support, of size $4$, and meet only in $\e$.

\begin{problem}\label{prob:dlessthan2k}
For $d<2k$, quantify the relation between $\dP(C_1^*,C_2^*)$ and the intersection $\supp(C_1^*)\cap\supp(C_2^*)$ of the supports, and use it either to settle Conjecture~\ref{conj:submax} or to explain the size of the gain at sub-maximum distance, such as the passage from $d=6$ to $d=4$ at $n=6$, $k=3$, which multiplies the propelinear bound by $19.20$ and the subspace optimum by only $8.56$.
\end{problem}

\subsection{Connection with classical nonlinear codes}\label{sec:classical}

Many of the supports in our constructions are nonlinear binary codes of size $2^k$ containing $\zerov$ that carry a propelinear structure, as do the classical nonlinear codes (Hadamard, Kerdock, Preparata, Nordstrom--Robinson). It is natural to ask whether the supports of our nonlinear codewords---for instance the six distinct nonlinear $(\rank,\dim K)$ types in $(8,8,4)$, namely $(5,2)$, $(6,0)$, $(6,1)$, $(7,0)$, $(7,1)$, $(8,1)$---are equivalent to any of these classical codes.

For the cliques we compute, of length at most $10$, the answer is negative, for a simple reason of length.  The first length relevant to our comparison
with these classical nonlinear code families is $n=16$: the Kerdock, Preparata and Nordstrom--Robinson codes all have length $\ge 16$, and the binary Hadamard code of length $8$ is the linear Reed--Muller code $\mathrm{RM}(1,3)$, with no nonlinear counterpart at that length. The nonlinear supports we find in $(8,8,4)$ are therefore not instances of the named classical families; they are nonlinear subsets of $\F_2^8$ of size $16$ that happen to carry a nondegenerate propelinear structure, with kernel and rank invariants spread across several values rather than concentrated at one or two types as at $(4,4,2)$ and $(6,6,3)$.

The first length at which an overlap could occur is $n=16$, and there in two regimes: the Nordstrom--Robinson code (Example~\ref{ex:NR}) would give codewords of order $256$, the regime of Corollary~\ref{cor:n16}, while the nonlinear propelinear Hadamard codes of length $16$, with $32$ codewords each, would give codewords of order $32$. Such codes exist: each of the four nonlinear Hadamard codes of length $16$ admits a propelinear structure, with $(\rank,\dim K)$ equal to $(6,3)$ and $(7,2)$ \cite{BaileraBorgesRifa} and to $(8,2)$ and $(8,1)$ \cite{RifaSuarez}. Both lie beyond the direct reach of our search machinery, although Corollary~\ref{cor:n16} already establishes a strict cardinality improvement at $(16,16,8)$. A concrete starting point for the structural question exists: the propelinear structures on the Nordstrom--Robinson code have been completely enumerated by Mogilnykh~\cite{Mogilnykh}, who found $338$ conjugacy classes of them, falling into $250$ isomorphism classes, and analyzed their extension to propelinear structures on the extended Hamming code of length $16$. We regard the systematic study of that regime, and of the role the classical nonlinear codes play as propelinear codewords, as the natural continuation of this line; we record it as an open problem.

\begin{problem}\label{prob:classical}
Determine the role of the classical nonlinear propelinear codes---Kerdock, Preparata, Nordstrom--Robinson and the nonlinear propelinear Hadamard codes---as codewords of propelinear subgroup codes: how many pairwise disjoint propelinear structures each supports, and whether codewords of this kind contribute to large packings at their parameters, beginning at length $16$.
\end{problem}

\subsection{Generalization to $\F_q$ with $q>2$}

The natural ambient group becomes $U_n^{(q)}=\F_q^n\rtimes\Gamma_n^{(q)}$, where $\Gamma_n^{(q)}=\F_q^*\wr S_n$ is the monomial group of $\F_q$-linear isometries of the Hamming space; for $q=2$ it reduces to $S_n$ and $U_n^{(2)}=U_n$. The definition of $\dP$, with logarithms to base $q$, carries over verbatim to subgroups of $U_n^{(q)}$, and so does the proof of Theorem~\ref{thm:metric}, which uses only the subgroup product formula; on linear codewords $\dP$ again restricts to $\dS$. The monotonicity theorem, Theorem~\ref{thm:singleton}, also carries over with the same proof: a codeword of order $q^k$ is a $p$-group, where $p$ is the characteristic, and so has subgroups of every order $q^j$ with $j\le k$. What does not transfer automatically is the rest of the machinery. The search code is written for $q=2$, and so is the closed form of Proposition~\ref{prop:refined_packing}, which counts involutions: for odd $q$ a codeword of order $q^k$ has odd order and contains none, and the analogous count is that of the nondegenerate subgroups of order $p$.

There is also an obstruction with no binary counterpart. The group $U_n^{(q)}$ has order $q^n(q-1)^n\,n!$, and if $p>n$, then $p$ divides neither $q-1$ nor $n!$. The translations $\F_q^n$ are then the unique Sylow $p$-subgroup of $U_n^{(q)}$, so every codeword, being a $p$-group, consists of translations. For prime $q$ the codewords are then exactly the linear ones, and no propelinear code exceeds $A_q(n,d,k)$. A gain over a prime field $\F_p$ thus requires $p\le n$, a condition that over $\F_2$ always holds. For $q=p^e$ with $e\ge 2$ the argument shows only that the codewords consist of translations, that is, they are additive subgroups of $\F_q^n$, and these need not be $\F_q$-subspaces. At $(4,4,2)$ over $\F_5$, for instance, all $806$ subgroups of order $25$ are linear, and the optimum is the spread, with $26$ codewords.

For prime $q$, whether a strict gain occurs when $p\leq n$ requires a separate study, of which we take the first step at $(4,4,2)$ over $\mathbb{F}_3$.

The group $U_4^{(3)}$ has $31\,104$ elements, and its subgroups of order $9$ can all be listed, as those of order $4$ in $U_n$ for Theorem~\ref{thm:additional}: a group of order $p^2$ is abelian, so each is cyclic or generated by two commuting elements of order $3$. Of the $994$ subgroups of order $9$, $930$ are nondegenerate, among them the $130$ two-dimensional subspaces of $\F_3^4$, and an integer program over all of them, closed with gap zero, yields a family of $28$ codewords meeting pairwise only in $\e$, against $A_3(4,4,2)=10$, the size of a spread. The family is deposited and verified from first principles like the binary ones. The strict improvement thus persists over $\F_3$ at the first parameter set of Theorem~\ref{thm:main}, with a factor of $2.8$, against $4.8$ over $\F_2$. Unlike over $\F_2$ at $n=4$ (Section~\ref{sec:no_linear}), requiring a linear codeword does not lower the optimum: some optimal families contain one.

\begin{problem}\label{prob:Fq}
Determine for which $q>2$ and $k$ the strict improvement of Theorem~\ref{thm:main} persists over $\F_q$, where, for prime $q$, it requires $p\le 2k$ and holds at $(4,4,2)$ over $\F_3$, and study there the analogue of Question~\ref{q:asymp}.
\end{problem}

\section*{Acknowledgments}
This work originated during a research stay of the first author at the
University of Rijeka, prompted by the talk \emph{Large constant dimension
subspace codes consisting of $k$-dimensional subspaces, pairwise intersecting
in at least $(k-2)$-dimensional subspaces}, given by Leo Storme at the
Seminar on Finite Mathematics in September 2019. The first author thanks the
University of Rijeka for its hospitality.

\section*{Funding}
The first author was supported by Gobierno de Aragón/FEDER through the recognized research group Álgebra y Geometría (E22\_26R). The second and third authors were supported by the {\rm C}roatian Science Foundation under the project number HRZZ-IP-2022-10-4571 and by European Union-NextGenerationEU, project number uniri-iz-25-46-KonGeoGraGru.

\section*{Competing interests}
The authors have no competing interests to declare that are relevant to the content of this article.

\section*{Use of AI tools}
The large language model Claude (Anthropic; several versions, most recently Claude Opus 5.5, used between June and December 2026) was used throughout this work: to write and debug parts of the code in the repository, to design computational checks, to draft and revise the text, and to propose arguments, including those behind Theorem~\ref{thm:cyclic} and Corollary~\ref{cor:fixedk}. All computational results were verified by the independent script described in Section~\ref{sec:verification}, every proof was checked by the authors, and the authors take full responsibility for the content of the paper.

\section*{Data availability}
The clique files, generation code and verification scripts supporting the
findings of this study are openly available in Zenodo at
\url{https://doi.org/10.5281/zenodo.25084130}.

\appendix
\setcounter{table}{0}
\renewcommand{\thetable}{A\arabic{table}}
\renewcommand{\theHtable}{A\arabic{table}}

\section{Complete listing of a clique of $24$ codewords for $(4,4,2)$}\label{app:clique24}

We list explicitly the $24$ nondegenerate propelinear codes of an optimal family for $\APnd(4,4,2)=24$. Each codeword is a subgroup of $U_4$ of order $4$; we display all four elements in the form $(x,\sigma)$, where $x\in\F_2^4$ is written as a $4$-bit string $x_1x_2x_3x_4$ and $\sigma\in S_4$ is in cycle notation on $\{1,2,3,4\}$ ($\id$ denotes the identity permutation).

The codewords are sorted by their support (as sorted tuples of binary vectors). All $\binom{24}{2}=276$ pairwise intersections in $U_4$ have been verified to equal $\{\e\}=\{(0000,\id)\}$, hence $\dP(C_i^*,C_j^*)=4$ for all $i\neq j$. Moreover, each codeword has been verified to be a closed subgroup of $U_4$ by direct computation of all $4\times 4=16$ products.

\begin{table}[H]
\centering
\caption{ An optimal clique realizing $\APnd(4,4,2)=24$.}
\label{tab:clique24}
\small
\begin{tabular}{clc}
\toprule
$i$ & Codeword $C_i^*$ & Type \\
\midrule
$1$ & $\{(0000,\id),\, (0001,\id),\, (0100,(1\,3)),\, (0101,(1\,3))\}$ & $\Z_2^2$ \\
$2$ & $\{(0000,\id),\, (0001,(1\,3)(2\,4)),\, (0100,(1\,3)(2\,4)),\, (0101,\id)\}$ & $\Z_4$ \\
$3$ & $\{(0000,\id),\, (0001,(1\,3)),\, (1010,(1\,3)),\, (1011,\id)\}$ & $\Z_2^2$ \\
$4$ & $\{(0000,\id),\, (0001,(2\,3)),\, (1110,\id),\, (1111,(2\,3))\}$ & $\Z_2^2$ \\
$5$ & $\{(0000,\id),\, (0010,(2\,4)),\, (0101,(2\,4)),\, (0111,\id)\}$ & $\Z_2^2$ \\
$6$ & $\{(0000,\id),\, (0010,\id),\, (1000,(2\,4)),\, (1010,(2\,4))\}$ & $\Z_2^2$ \\
$7$ & $\{(0000,\id),\, (0011,(1\,2\,4\,3)),\, (0101,(1\,3\,4\,2)),\, (1001,(1\,4)(2\,3))\}$ & $\Z_4$ \\
$8$ & $\{(0000,\id),\, (0011,(1\,4\,3\,2)),\, (0101,(1\,3)(2\,4)),\, (1001,(1\,2\,3\,4))\}$ & $\Z_4$ \\
$9$ & $\{(0000,\id),\, (0011,(1\,2)),\, (1100,(3\,4)),\, (1111,(1\,2)(3\,4))\}$ & $\Z_2^2$ \\
$10$ & $\{(0000,\id),\, (0011,(1\,2)(3\,4)),\, (1100,(1\,2)),\, (1111,(3\,4))\}$ & $\Z_2^2$ \\
$11$ & $\{(0000,\id),\, (0011,\id),\, (1101,(1\,2)),\, (1110,(1\,2))\}$ & $\Z_2^2$ \\
$12$ & $\{(0000,\id),\, (0100,(1\,2)(3\,4)),\, (1000,(1\,2)(3\,4)),\, (1100,\id)\}$ & $\Z_4$ \\
$13$ & $\{(0000,\id),\, (0100,(1\,4)),\, (1001,\id),\, (1101,(1\,4))\}$ & $\Z_2^2$ \\
$14$ & $\{(0000,\id),\, (0100,\id),\, (1011,(1\,3)),\, (1111,(1\,3))\}$ & $\Z_2^2$ \\
$15$ & $\{(0000,\id),\, (0100,(3\,4)),\, (1011,(3\,4)),\, (1111,\id)\}$ & $\Z_2^2$ \\
$16$ & $\{(0000,\id),\, (0101,(1\,3\,2\,4)),\, (0110,(1\,4\,2\,3)),\, (1100,(1\,2)(3\,4))\}$ & $\Z_4$ \\
$17$ & $\{(0000,\id),\, (0101,(1\,2\,3\,4)),\, (1010,(1\,4\,3\,2)),\, (1111,(1\,3)(2\,4))\}$ & $\Z_4$ \\
$18$ & $\{(0000,\id),\, (0110,(1\,4)(2\,3)),\, (1001,(2\,3)),\, (1111,(1\,4))\}$ & $\Z_2^2$ \\
$19$ & $\{(0000,\id),\, (0110,(2\,3)),\, (1001,(1\,4)),\, (1111,(1\,4)(2\,3))\}$ & $\Z_2^2$ \\
$20$ & $\{(0000,\id),\, (0110,\id),\, (1011,(2\,3)),\, (1101,(2\,3))\}$ & $\Z_4$ \\
$21$ & $\{(0000,\id),\, (0110,(1\,4)),\, (1011,(1\,4)),\, (1101,\id)\}$ & $\Z_2^2$ \\
$22$ & $\{(0000,\id),\, (0111,(2\,4)),\, (1000,\id),\, (1111,(2\,4))\}$ & $\Z_2^2$ \\
$23$ & $\{(0000,\id),\, (0111,(1\,3)(2\,4)),\, (1010,\id),\, (1101,(1\,3)(2\,4))\}$ & $\Z_4$ \\
$24$ & $\{(0000,\id),\, (1001,(1\,4\,3\,2)),\, (1010,(1\,3)(2\,4)),\, (1100,(1\,2\,3\,4))\}$ & $\Z_4$ \\
\bottomrule
\end{tabular}
\end{table}

\paragraph{Structural features of the clique.} Among the $24$ codewords, exactly $18$ distinct supports appear. Six pairs of consecutive entries in the table share the same support but carry distinct propelinear structures that disagree on every nonzero element, so they are disjoint as subgroups of $U_4$:
\[
(1,2),\quad (7,8),\quad (9,10),\quad (14,15),\quad (18,19),\quad (20,21).
\]
For example, codewords $1$ and $2$ both have support $\{0000,0001,0100,0101\}$ (a $2$-dimensional subspace of $\F_2^4$), but their permutation maps disagree on the three nonzero elements of the support: codeword $1$ assigns $\id$ to $0001$, $(1\,3)$ to $0100$ and $(1\,3)$ to $0101$, while codeword $2$ assigns $(1\,3)(2\,4)$ to $0001$, $(1\,3)(2\,4)$ to $0100$ and $\id$ to $0101$. The only common element is $\e$, so $\dP(C_1^*,C_2^*)=4$.

Of the $18$ distinct supports, $15$ are subspaces of $\F_2^4$ and $3$ are nonlinear codes of size $4$ containing $\zerov$. The four codewords with nonlinear support are $7$, $8$, $16$ and $24$; these realize three distinct nonlinear supports, since codewords $7$ and $8$ share the support $\{0000,0011,0101,1001\}$. As a group, each codeword is isomorphic to either $\Z_2^2$ or $\Z_4$, the only two groups of order $4$; the clique contains $15$ of the former and $9$ of the latter. The four codewords with nonlinear support are all of type $\Z_4$; in each, the two generators carry $4$-cycles and their common square a product of two transpositions. This permutation pattern does not by itself force a nonlinear support: codeword $17$ has the same pattern on the subspace $\{0000,0101,1010,1111\}$.

In codewords $7$, $8$, $16$, $17$ and $24$, every $\pi_v$ with $v\ne\zerov$ moves all four coordinates: it is either a $4$-cycle or a product of two transpositions. This is strictly stronger than spread-compatibility (Section~\ref{sec:product}), which only requires $\pi_v\ne\id$; nine of the $24$ codewords are spread-compatible. The five codewords form the largest conjugacy class of the clique. That the class contains no other codeword is no accident: conjugation in $U_4$ preserves the cycle type of each permutation component, so the property is a class invariant.

Four of the five, $7$, $8$, $16$ and $24$, are full propelinear in the sense of Section~\ref{sec:product}. Codeword $17$ is not: its support contains $1111$, and $\pi_{1111}=(1\,3)(2\,4)\ne\id$. Being full propelinear is therefore not invariant under conjugation, unlike the property above. The four full propelinear codewords are exactly those with nonlinear support, and at this length this is forced. In $U_4$ there are $22$ codewords of order $4$ whose nonidentity elements all have fixed-point-free permutations. One checks that $6$ of them have as support a subspace $\{0000,u,\bar u,1111\}$, with $u$ of weight $2$ and $\bar u$ its complement, and the other $16$ have as support $0000$ together with three vectors of weight $2$ sharing a coordinate; only the latter avoid $1111$. The detailed structural analysis of the clique---its group structure, rank, kernel dimension, and conjugacy classes---is given in Section~\ref{sec:structural}.


\begin{thebibliography}{99}

\bibitem{AdinHegedusRoichman}
R.~M.~Adin, P.~Heged\"us, Y.~Roichman.
\newblock Higher Lie characters and root enumeration in classical Weyl groups.
\newblock \emph{J.\ Algebra} 664:26--72, 2025.

\bibitem{ArmarioBaileraEgan}
J.~A.~Armario, I.~Bailera, R.~Egan.
\newblock Butson full propelinear codes.
\newblock \emph{Des.\ Codes Cryptogr.} 91:333--351, 2023.

\bibitem{nonabelian-wreath}
S.~Askary, N.~Biranvand, F.~Shirjian.
\newblock New constructions of orbit codes based on imprimitive wreath products and wreathed tensor products.
\newblock \emph{Rend.\ Circ.\ Mat.\ Palermo (2)} 73:85--98, 2024.

\bibitem{BaileraBorgesRifa}
I.~Bailera, J.~Borges, J.~Rif\`a.
\newblock On Hadamard full propelinear codes with associated group $C_{2t}\times C_2$.
\newblock \emph{Adv.\ Math.\ Commun.} 15(1):35--54, 2021.

\bibitem{BGH}
H.~Bauer, B.~Ganter, F.~Hergert.
\newblock Algebraic techniques for nonlinear codes.
\newblock \emph{Combinatorica} 3:21--33, 1983.

\bibitem{BMRS}
J.~Borges, I.~Yu.~Mogilnykh, J.~Rif\`a, F.~I.~Solov'eva.
\newblock Structural properties of binary propelinear codes.
\newblock \emph{Adv.\ Math.\ Commun.} 6(3):329--346, 2012.

\bibitem{CHM}
S.~Chowla, I.~N.~Herstein, W.~K.~Moore.
\newblock On recursions connected with symmetric groups~I.
\newblock \emph{Canad.\ J.\ Math.} 3:328--334, 1951.

\bibitem{climent-abelian}
J.-J.~Climent, V.~Requena, X.~Soler-Escrivà.
\newblock A construction of Abelian non-cyclic orbit codes.
\newblock \emph{Cryptogr.\ Commun.} 11:839--852, 2019.

\bibitem{DLRS}
J.~D'haeseleer, G.~Longobardi, A.-E.~Riet, L.~Storme.
\newblock Maximal sets of $k$-spaces pairwise intersecting in at least a $(k-2)$-space.
\newblock \emph{Electron.\ J.\ Combin.} 29(1):P1.58, 2022.

\bibitem{EtzionSilberstein}
T.~Etzion, N.~Silberstein.
\newblock Codes and designs related to lifted MRD codes.
\newblock \emph{IEEE Trans.\ Inform.\ Theory} 59(2):1004--1017, 2013.

\bibitem{EtzionVardyPerfect}
T.~Etzion, A.~Vardy.
\newblock Perfect binary codes: constructions, properties, and enumeration.
\newblock \emph{IEEE Trans.\ Inform.\ Theory} 40:754--763, 1994.

\bibitem{EtzionVardy}
T.~Etzion, A.~Vardy.
\newblock Error-correcting codes in projective space.
\newblock \emph{IEEE Trans.\ Inform.\ Theory} 57(2):1165--1173, 2011.

\bibitem{ForneySloaneTrott}
G.~D.~Forney, Jr., N.~J.~A.~Sloane, M.~D.~Trott.
\newblock The Nordstrom--Robinson code is the binary image of the octacode.
\newblock In: \emph{Coding and Quantization} (DIMACS/IEEE Workshop, 1992), R.~Calderbank, G.~D.~Forney, Jr., N.~Moayeri (eds.), Amer.\ Math.\ Soc., Providence, RI, 1993, pp.~19--26.

\bibitem{HKK}
A.~R.~Hammons, P.~V.~Kumar, A.~R.~Calderbank, N.~J.~A.~Sloane, P.~Solé.
\newblock The $\Z_4$-linearity of Kerdock, Preparata, Goethals, and related codes.
\newblock \emph{IEEE Trans.\ Inform.\ Theory} 40(2):301--319, 1994.

\bibitem{Bayreuth}
D.~Heinlein, M.~Kiermaier, S.~Kurz, A.~Wassermann.
\newblock Tables of subspace codes.
\newblock Preprint, arXiv:1601.02864, 2016. Online database at \url{http://subspacecodes.uni-bayreuth.de}.

\bibitem{Hirschfeld}
J.~W.~P.~Hirschfeld.
\newblock \emph{Projective Geometries over Finite Fields}, 2nd ed.
\newblock Oxford Mathematical Monographs, Clarendon Press, Oxford, 1998.

\bibitem{HonoldKiermaier}
T.~Honold, M.~Kiermaier, S.~Kurz.
\newblock Constructions and bounds for mixed-dimension subspace codes.
\newblock \emph{Adv.\ Math.\ Commun.} 10(3):649--682, 2016.

\bibitem{HiGHS}
Q.~Huangfu, J.~A.~J.~Hall.
\newblock Parallelizing the dual revised simplex method.
\newblock \emph{Math.\ Program.\ Comput.} 10(1):119--142, 2018.

\bibitem{JamesKerber}
G.~James, A.~Kerber.
\newblock \emph{The Representation Theory of the Symmetric Group}.
\newblock Encyclopedia of Mathematics and its Applications 16, Addison-Wesley, Reading, MA, 1981.

\bibitem{KK}
R.~Koetter, F.~R.~Kschischang.
\newblock Coding for errors and erasures in random network coding.
\newblock \emph{IEEE Trans.\ Inform.\ Theory} 54(8):3579--3591, 2008.

\bibitem{KohnertKurz}
A.~Kohnert, S.~Kurz.
\newblock Construction of large constant dimension codes with a prescribed minimum distance.
\newblock In: \emph{Mathematical Methods in Computer Science}, LNCS 5393:31--42. Springer, 2008.

\bibitem{KunduMondal}
R.~Kundu, S.~Mondal.
\newblock Powers in wreath products of finite groups.
\newblock \emph{J.\ Group Theory} 25(5):941--964, 2022.

\bibitem{ManganielloGR}
F.~Manganiello, E.~Gorla, J.~Rosenthal.
\newblock Spread codes and spread decoding in network coding.
\newblock In \emph{Proc.\ IEEE Int.\ Symp.\ Inform.\ Theory (ISIT)}, pp.~851--855, 2008.

\bibitem{Mitchell}
S.~Mitchell, M.~O'Sullivan, I.~Dunning.
\newblock PuLP: a linear programming toolkit for Python.
\newblock The University of Auckland, 2011.\\ \url{https://github.com/coin-or/pulp}

\bibitem{Mogilnykh}
I.~Yu.~Mogilnykh.
\newblock On extending propelinear structures of the Nordstrom--Robinson code to the Hamming code.
\newblock \emph{Problems of Information Transmission} 52(3):289--298, 2016.

\bibitem{OrumJoslyn}
C.~Orum, C.~A.~Joslyn.
\newblock Valuations and metrics on partially ordered sets.
\newblock Preprint, arXiv:0903.2679 [math.CO], 2009.

\bibitem{PhelpsVillanueva}
K.~T.~Phelps, M.~Villanueva.
\newblock On perfect codes: rank and kernel.
\newblock \emph{Des.\ Codes Cryptogr.} 27:183--194, 2002.

\bibitem{RBH}
J.~Rif\`a, J.~M.~Basart, L.~Huguet.
\newblock On completely regular propelinear codes.
\newblock In \emph{Applied Algebra, Algebraic Algorithms and Error-Correcting Codes (AAECC-6)}, Lecture Notes in Comput.\ Sci.\ 357, Springer, 1989, pp.~341--355.

\bibitem{RifaPujol}
J.~Rifà, J.~Pujol.
\newblock Translation invariant propelinear codes.
\newblock \emph{IEEE Trans.\ Inform.\ Theory} 43(2):590--598, 1997.

\bibitem{RifaSuarez}
J.~Rif\`a i Coma, E.~Su\'arez Canedo.
\newblock About a class of Hadamard propelinear codes.
\newblock \emph{Electron.\ Notes Discrete Math.} 46:289--296, 2014.

\bibitem{RT-irreducible}
J.~Rosenthal, A.-L.~Trautmann.
\newblock A complete characterization of irreducible cyclic orbit codes and their Plücker embedding.
\newblock \emph{Des.\ Codes Cryptogr.} 66:275--289, 2013.

\bibitem{Rotman}
J.~J.~Rotman.
\newblock \emph{An Introduction to the Theory of Groups}, 4th ed.
\newblock Graduate Texts in Mathematics 148, Springer, New York, 1995.

\bibitem{Scharf}
T.~Scharf.
\newblock \"Uber Wurzelanzahlfunktionen voller monomialer Gruppen.
\newblock Dissertation, Universit\"at Bayreuth, 1991. \emph{Bayreuth.\ Math.\ Schr.} 38:99--207, 1991.

\bibitem{SilvaKK}
D.~Silva, F.~R.~Kschischang, R.~Koetter.
\newblock A rank-metric approach to error control in random network coding.
\newblock \emph{IEEE Trans.\ Inform.\ Theory} 54(9):3951--3967, 2008.

\bibitem{TMR-orbit}
A.-L.~Trautmann, F.~Manganiello, J.~Rosenthal.
\newblock Orbit codes --- a new concept in the area of network coding.
\newblock In \emph{Proc.\ IEEE Information Theory Workshop (ITW)}, Dublin, 2010, pp.~1--4.

\bibitem{TMBR-cyclic}
A.-L.~Trautmann, F.~Manganiello, M.~Braun, J.~Rosenthal.
\newblock Cyclic orbit codes.
\newblock \emph{IEEE Trans.\ Inform.\ Theory} 59(11):7386--7404, 2013.


\end{thebibliography}
\end{document}